\documentclass[10pt,reqno,twoside,a4paper]{amsart}
\usepackage{orcidlink}
\usepackage{hyperref, parskip, xcolor}
\usepackage[margin=1.3in]{geometry}
\usepackage{amsfonts,amsmath,amssymb,amsthm, mathrsfs, todonotes}
\usepackage{mathtools}
\usepackage{todonotes}

\newtheorem{theorem}{Theorem}[section]
\newtheorem{lemma}[theorem]{Lemma}
\newtheorem{proposition}[theorem]{Proposition}
\theoremstyle{definition}
\newtheorem{definition}[theorem]{Definition}
\newtheorem{example}[theorem]{Example}

\newtheorem{corollary}[theorem]{Corollary}
\theoremstyle{remark}

\newtheorem*{theoremnonum}{Theorem}

\newcommand{\calB}{{\mathcal{B}}}

\newcommand{\calH}{{\mathcal{H}}}

\newcommand{\calK}{{\mathcal{K}}}

\newcommand{\calM}{{\mathcal{M}}}

\newcommand{\ip}[1]{\left\langle #1 \right\rangle}
\newcommand{\norm}[1]{\left\lVert #1 \right\rVert}
\newcommand{\abs}[1]{\left\lvert #1 \right\rvert}

\renewcommand{\le}{\leqslant}
\renewcommand{\ge}{\geqslant}

\newcommand{\dd}{\,\mathrm d}

\newcommand{\R}{\mathbb R}

\newcommand{\Z}{\mathbb Z}

\newcommand{\C}{\mathbb C}

\newcommand{\B}{\mathbb{B}^d}
\newcommand{\Sph}{\partial\mathbb{B}^d}

\numberwithin{equation}{section}

\begin{document}

\title[Superharmonically weighted Dirichlet spaces on the unit ball]{A multivariate local Douglas formula and Superharmonically weighted Dirichlet spaces on the Euclidean unit ball}

\author[Ashish Kujur]{Ashish Kujur}
\address{School of Mathematics \\
Indian Institute of Science Education and Research \\
Thiruvananthapuram.}
\email{ashishkujur23@iisertvm.ac.in}
\thanks{}

\author[Md. Ramiz Reza]{Md. Ramiz Reza }
\address{Department of Mathematics and Statistics \\
Aliah University \\
Kolkata.}
\email{ramiz.math@aliah.ac.in}
\thanks{}

\begin{abstract}
    For a finite positive Borel measure $\mu$ supported on $\overline{\B},$ the closure of the Euclidean unit ball in $\mathbb C^d,$ we study the associated superharmonically weighted Dirichlet space $\mathscr D(\mu).$ We obtain a multivariate version of the local Douglas formula for computing local Dirichlet integral of a holomorphic function on the unit ball $\B.$ As an application of this formula we show that the coordinate multiplication tuple $(M_{z_1},\ldots,M_{z_d})$ on $\mathscr D(\mu)$ acts as a jointly completely hyperexpansive tuple, and is a joint $2$-isometry when $\mu$ is supported on $\Sph.$ Finally, we establish a domination principle for cyclicity in $\mathscr D(\mu):$ whenever $f,g\in\mathscr D(\mu)$ satisfy $|g|\leqslant |f|$ on $\B$, cyclicity of $g$ implies cyclicity of $f.$
\end{abstract}

\maketitle

\section{Introduction}

For $d\in \mathbb N,$ the symbol $\B$ denotes the open unit ball in the Euclidean space $\mathbb C^d,$ that is, $\B :=\{ z\in \mathbb C^d : \norm{z}= \sqrt{|z_1|^2+\cdots+ |z_d|^2} < 1\}.$ In the work of Richter \cite{Richter91} and Aleman \cite[Ch. IV]{1993multiplication}, the theory of weighted Dirichlet spaces and their associated multiplication operators is well developed in one complex variable and it has revealed a fruitful connection between function theory, potential theory, and operator theory. The purpose of this paper is to investigate corresponding function-theoretic and operator-theoretic structures in several complex variables, with particular emphasis on superharmonically weighted Dirichlet spaces on the Euclidean unit ball $\B$ of $\mathbb C^d.$ While Chavan et al. in \cite{MR4137699} made some progress in this direction, particularly for harmonically weighted Dirichlet space on $\B$, some questions remained open, see \cite[Question 1.2 (a)]{MR4137699}. In the present work, we address these questions and further extend the theory to superharmonically weighted Dirichlet spaces, building on a several-variable counterpart of the local Douglas formula.

We use $M_+(\overline{\B})$ denotes the set of all finite non negative Borel measure supported on the closed unit ball $\overline{\B}.$ Set $\Sph:=\{\zeta\in \mathbb C^d:\norm{\zeta}=1\}. $ Let $\mu\in M_+(\overline{\B})$ and decompose $\mu=\mu_1+\mu_2$ with $\mu_1=\mu|_{\B}$ and $\mu_2=\mu|_{\Sph}$. The corresponding generalized Green potential $U_{\mu}$ is defined by
\begin{align*}
    U_{\mu}(z) :=  
   d \int_{\B} \frac{\,G(z,\zeta)}{1-\norm{\zeta}^{2}}\, d\mu_1(\zeta) 
    + \int_{\Sph} P(z,\zeta)\, d\mu_2(\zeta),\qquad z\in \B,
\end{align*}
where $G$ and $P$ denote the Green function and the Euclidean Poisson kernel of $\B$, respectively. Let $V$ denote normalized Lebesgue volume measure on $\B$. The potential $U_\mu$ is nonnegative and superharmonic, and may take the value $+\infty$ at an interior atom. For $\psi\in C_c^\infty(\B)$, Green representation (Proposition \ref{prop:GreenRep}) and harmonicity of $P(\cdot,\zeta)$ give
\begin{equation*}
    \int_{\B}U_\mu(z)(-\Delta\psi)(z)\dd V(z)=d\int_{\B}\frac{\psi(\zeta)}{1-\norm{\zeta}^2}\dd\mu_1(\zeta).
\end{equation*}
Here $\Delta$ is the complex Laplacian used in Section 2. The interchange of integrals is justified by $\int_{\B}U_\mu\dd V=\mu(\overline{\B})$, as computed in the proof of Proposition \ref{prop:polynomial-density}. Thus harmonicity forces $\mu_1=0$. Conversely, if $\mu_1=0$, then $U_\mu$ is a Poisson integral and hence harmonic.

Let $\operatorname{Hol}(\B)$ denote the holomorphic functions on $\B$ and $H^2(\B)$ the Hardy space. For $f\in\operatorname{Hol}(\B)$, define the extended-valued Dirichlet integral by
\begin{equation*}
    D_\mu(f):=\frac1d\int_{\B}\norm{\nabla f(z)}^2U_\mu(z)\dd V(z)\in[0,+\infty].
\end{equation*}
The corresponding superharmonically weighted Dirichlet space is
\begin{align*}
    \mathscr D(\mu):=\{f\in H^2(\B):D_\mu(f)<\infty\}.
\end{align*}
In particular, $\mathscr D(0)=H^2(\B).$ The factor $1/d$ agrees with the norm convention in \cite[Section 3]{MR4137699} for boundary measures. The factor $d$ in the interior part of $U_\mu$ ensures that the normalized Green kernel tends to the Poisson kernel, in view of Lemma \ref{lem:Green-normal}. In case of $\mu=\delta_{\zeta},$ the Dirac delta measure at $\zeta\in \overline{\B},$ we write $D_{\zeta}(f)$ for $D_{\mu}(f),$ write $\mathscr D(\zeta):=\mathscr D(\delta_\zeta),$ and refer to $D_{\zeta}(f)$ as the \textit{local Dirichlet integral of $f$ at $\zeta.$} The study of local Dirichlet integral $D_{\zeta}(f)$ is essential in the study of weighted Dirichlet integral $D_{\mu}(f),$ as it follows that
\begin{align*}
    D_{\mu}(f)= \int_{\overline{\B}} D_{\zeta}(f)\,d\mu(\zeta),\qquad f\in \mathscr D(\mu).
\end{align*}

There is an intimate relation between the local Dirichlet integral $D_{\zeta}(f)$ of $f$ and its global boundary data. The Hardy--Stein identity, which in the one-variable Dirichlet space literature is also referred to as the Littlewood--Paley formula, gives such a relation for the case of $\zeta\in\mathbb{B}^d$.  To state the result in our preferred form, let $\sigma$ denote the normalized Lebesgue surface area measure on $\Sph.$  For a function $f\in H^2(\B),$ we use $f^*\in L^2(\Sph,\dd\sigma)$ to denote the non-tangential boundary limit function of $f$ which exist a.e. [$\sigma$] on $\Sph.$

\begin{theoremnonum}[Hardy--Stein identity]
    Let $\zeta\in\B$ and  $f\in H^2(\B).$ Then \begin{equation*}
            D_{\zeta} (f)= \int_{\Sph}\frac{|f^*(\eta)-f(\zeta)|^2}{\norm{\eta-\zeta}^{2d}}\,\dd\sigma(\eta).
        \end{equation*}
\end{theoremnonum}
See Proposition \ref{prop:hardy-stein} for the details. The above mentioned identity has been extended for $\zeta\in \Sph$ by Richter and Sundberg in  \cite[Proposition 2.2]{MR1116495} for the case of $d=1$, which is known as \textit{local Douglas formula} in the literature, see also \cite[Section 2]{sarason1997local}. The local Douglas formula played a crucial role in obtaining several results concerning weighted Dirichlet space $\mathscr D(\mu)$ for the case of $d=1.$ One of the objectives of the present work is to establish an appropriate several-variable counterpart of this formula for $\zeta\in \Sph$ and $d >1$. Our first main result in this article is the following:
\begin{theorem}\label{thm:LocalDouglas}
    Let $\zeta\in \Sph.$ The identities in parts (b) and (c) are understood in $[0,+\infty]$. Then the following statements hold:     
    \begin{enumerate}
        \item[(a)] If $f\in \mathscr D(\zeta),$ then $f\in H^2(\B)$ and the radial limit $f^*(\zeta):=\lim\limits_{r\to 1^{-}}f(r\zeta)$ exists.
        \item[(b)] If $f\in H^2(\B)$ and the radial limit $f^*(\zeta):=\lim\limits_{r\to 1^{-}}f(r\zeta)$ exists, then  \begin{equation*}
            D_{\zeta} (f)= \int_{\Sph}\frac{|f^*(\eta)-f^*(\zeta)|^2}{\norm{\eta-\zeta}^{2d}}\,\dd\sigma(\eta).
        \end{equation*}

        \item[(c)] If $f\in H^2(\B),$ then we have, \begin{equation*}
            \lim_{r\to 1^{-}} D_{r\zeta} (f) = D_{\zeta} (f).
        \end{equation*}
        \end{enumerate}     
\end{theorem}

The above result provides a function-theoretic foundation for the subsequent analysis for the superharmonically weighted Dirichlet spaces $\mathscr D(\mu),$ where $\mu\in M_+(\overline{\B}).$ It follows that $\mathscr D(\mu) \subset H^2(\B)$ and it is a reproducing kernel Hilbert space w.r.t the norm given by
\begin{align*}
    \norm{f}^2_{\mathscr D(\mu)}:= \norm{f}^2_{H^2(\B)} + \frac{1}{d}\int_{\B}\norm{\nabla f(z)}^2U_{\mu}(z)\dd V(z) 
\end{align*}
Our investigation on the Hilbert space $\mathscr D(\mu)$  leads to several function-theoretic and operator-theoretic results. Among the principal contributions are the study of the properties of the coordinate multiplication tuple
\begin{align*}
 M_z=(M_{z_1},\ldots,M_{z_d}),
\qquad
M_{z_j}f(z)=z_jf(z),\qquad f\in \mathscr D(\mu).
 \end{align*}
 Our second main result is the following which extend the results \cite[Theorem 5.1]{Richter91} and \cite[Ch. 4, Theorem 1.10]{1993multiplication} in several variable.
 \begin{theorem}\label{m exp}
    Let $\mu\in M_+(\overline{\B}).$ The operator $M_{z_j}$ defines a bounded operator on $\mathscr D(\mu)$ for each $j=1,\ldots,d.$ The commuting tuple $ M_z=(M_{z_1},\ldots,M_{z_d})$ is jointly cyclic, analytic and jointly completely hyperexpansive. Moreover, the tuple $M_z$ is joint $2$-isometry if and only if the measure $\mu$ is supported on $\Sph.$  
 \end{theorem}
For measures supported on $\Sph$, Theorem \ref{m exp} answers Question 1.2(a) of Chavan, Gupta, and Reza \cite{MR4137699} affirmatively for every finite positive Borel measure. Together with their Theorem 3.4, this gives an affirmative answer to both parts of their question. See also \cite[Proposition 3.5]{MR4137699} for the connection with the Carleson measure property of Poisson extensions.

 We remark that unlike the case of $d=1$ as shown in \cite[Ch. IV, Theorem 2.5]{1993multiplication}, the operator $M_z$ on $\mathscr D(\mu)$ doesn't serve as model of every jointly cyclic, analytic, jointly completely hyperexpansive operator when $d>1.$ We refer the readers to \cite[Example 5.5]{MR4137699} and Example \ref{failure of model} of this article for the details.

We also explore the properties of the cyclic vectors in weighted Dirichlet spaces. In the classical one-variable theory, Richter and Sundberg in \cite[Corollary 5.5]{MR1116495} established a useful principle relating point-wise domination of holomorphic functions to inclusion of the invariant subspaces they generate, see also the work of Aleman in \cite[IV Corollary 4.4]{1993multiplication} for the similar result in case of superharmonically weighted Dirichlet space. In this work we obtained a natural extension of this cyclicity principle to the multivariable weighted Dirichlet space setting. More precisely, 

\begin{theorem}
Let $\mu\in M_+(\overline{\B}).$ Suppose $f,g\in \mathscr D({\mu})$ satisfy
$$
|g(z)|\le |f(z)|,\qquad z\in\B,
$$
then $
g\in[f],$
where \([f]\) denotes the joint invariant subspace generated by \(f\) under the coordinate multiplication tuple $M_z$. In particular, \([g]\subseteq[f]\), and consequently, joint cyclicity of \(g\) implies joint cyclicity of \(f\).  
\end{theorem}

 The paper is organized as follows. In Section 2, we begin with some potential theoretical preliminaries involving some properties of Green's function and Poisson kernel which will be essential in establishing the main results of this article. In Section 3, we study the local Dirichlet integral and associated local Dirichlet space. In Section 4, we introduce and study the superharmonically weighted Dirichlet spaces associated with every finite positive Borel measure supported on the closed unit ball. The subsequent section is devoted to the operator-theoretic consequences, including joint \(2\)-isometry and complete hyperexpansivity of the coordinate multiplication tuple. In Section 6, we conclude with the principle relating point-wise domination of holomorphic functions to inclusion of the invariant subspaces they generate.

\section{Potential Theoretic Preliminaries}
In this section we establish a few properties of Green's function and Poisson kernel which will be essential in establishing our main results. The Poisson kernel $P(z,\zeta)$ for the Euclidean ball in $\mathbb R^{2d}$ is given by 
\begin{equation}\label{eq:Poisson}
P(z,\zeta)=\frac{1-\norm{z}^2}{\norm{z-\zeta}^{2d}},\qquad z\in \B,\,\,\zeta\in \Sph.
\end{equation}
We note down two important identity involving Poisson kernel which will be used repeatedly in the later part. 
\begin{equation}\label{eq:Pnorm}
\int_{\Sph}P(z,\eta)\,\dd\sigma(\eta)=1,\qquad z\in\B.
\end{equation}
\begin{equation}\label{eq:Poisson-normal}
   \lim_{r\to 1^{-}} \frac{P(r\zeta, \eta)}{1-r} = \frac{2}{\norm{\eta - \zeta}^{2d}},\qquad \zeta\in \Sph, \,\,\eta \in \Sph \setminus \{ \zeta \}. 
\end{equation}
The proof of \eqref{eq:Poisson-normal} is immediate. See \cite[]{zbMATH03779725} for the proof of \eqref{eq:Pnorm} and other properties of the Poisson kernel. We use the complex Laplacian
\begin{equation*}
    \Delta=\sum_{j=1}^d \frac{\partial^2}{\partial z_j\,\partial \overline{z}_j},
\end{equation*}
so that the real Laplacian $\Delta_{\R}=4\Delta$ on $\R^{2d}\cong\C^d$. For $f\in \operatorname{Hol}(\B)$ we write
\begin{equation*}
    \nabla f=\left(\frac{\partial f}{\partial z_1},\dots,\frac{\partial f}{\partial z_d}\right),\qquad
\norm{\nabla f}^2=\sum_{j=1}^d \left|\frac{\partial f}{\partial z_j}\right|^2.
\end{equation*}
We quickly remark that if $f$ is holomorphic on $\B$, then $\Delta|f|^2=\norm{\nabla f}^2$.
This is easy to see for $\partial f/\partial \overline z_j=0$,
\begin{equation*}
    \frac{\partial^2}{\partial z_j\partial \overline z_j}(f\overline f)
=\frac{\partial f}{\partial z_j}\frac{\partial \overline f}{\partial \overline z_j}
=\left|\frac{\partial f}{\partial z_j}\right|^2.
\end{equation*}
Summing over $j$ gives the claim.

Following \cite[Definition 1.5.2]{MR2526019}, we recall the Green function $G(z,w)$ of $\B$, normalized with respect to $-\Delta$ and the normalized volume measure $V$.  For $d\ge 2$ and $z,w \in \B$ with $z \ne w$ and $z \ne 0$, 
\begin{equation}\label{eq:Green_n_ge_2}
G(z,w)=\frac{1}{d(d-1)}\left(\norm{z-w}^{2-2d}-\norm{z}^{2-2d}\,\norm{\frac{z}{\norm{z}^2}-w}^{2-2d}\right).
\end{equation}
For $w\in\B\setminus\{0\}$, the continuous extension at $z=0$ is given by
\begin{equation*}
    G(0,w)=\frac{\norm{w}^{2-2d}-1}{d(d-1)}.
\end{equation*}
For $d=1$ (the unit disk $\mathbb D$), the Green function is given by 
\begin{equation}\label{eq:Green_n_eq_1}
G(z,w)=2\log\left|\frac{1-\overline{w}z}{z-w}\right|,\qquad z,w\in\mathbb D,\ z\neq w.
\end{equation}
In both cases, $G(\cdot,w)$ extends continuously to $\overline\B\setminus\{w\}$ and $G(\eta,w)=0$ on $\Sph$. Moreover, $G(z,w) \to +\infty$ as $z\to w$, and we set $G(w,w)=+\infty$. 

Set
    \begin{equation*}
        \varphi (z,w) := \frac{( 1-\norm{z}^2 )(1-\norm{w}^2)}{\norm{z-w}^{2}}, \qquad z,w \in \B, z\ne w.
    \end{equation*}

    A quick computation (see \cite[Theorem 4.1.5]{zbMATH01531134}) shows that 
    \begin{equation}
        G(z,w) = 
        \begin{cases}
            \log (1+\varphi(z,w)), & d=1 \\
            \frac{1}{d(d-1)} (1-(1+\varphi(z,w))^{1-d}) \norm{z-w}^{2-2d}, &d \ge 2.
        \end{cases}
        \label{eq:alt-green}
    \end{equation}
In particular, $G(z,w)=G(w,z)$ for $z,w\in\B$. Now we note down a couple of useful estimates of $G(z,w).$ 
\begin{lemma}\label{GE}
    Let $z,w \in \B$ with $z \ne w$. Then
    \begin{equation*}
        \frac{(1-\norm{z}^2)(1-\norm{w}^2)}{d\,4^d} \le G(z,w) \le \frac{(1-\norm{z}^2)(1-\norm{w}^2)} {d\,\norm{z-w}^{2d}}.
    \end{equation*}
    \label{lem:Green-estimate}
\end{lemma}

\begin{proof}
    For $z,w \in \B$ with $z \ne w$, it follows from Equation
    \eqref{eq:alt-green} that
    \begin{equation*}
        G(z,w)=\frac{1}{d}
        \int_{\norm{z-w}^2}^{\norm{z-w}^2+(1-\norm{z}^2)(1-\norm{w}^2)}
        t^{-d}\,\dd t.
    \end{equation*}
    Observe that
    \begin{equation*}
        \norm{z-w}^2+(1-\norm{z}^2)(1-\norm{w}^2)
        =1-2\operatorname{Re}\ip{z,w}+\norm{z}^2\norm{w}^2
        \le (1+\norm{z}\norm{w})^2 \le 4.
    \end{equation*}
    Consequently, we have
    \begin{equation*}
        \frac{(1-\norm{z}^2)(1-\norm{w}^2)}{d\,4^d}
        \le G(z,w)
        \le \frac{(1-\norm{z}^2)(1-\norm{w}^2)}
        {d\,\norm{z-w}^{2d}}.
    \end{equation*}
    This completes the proof.
\end{proof}
 We will be using the following notation throughout the article. For two family of number say $(A_i)_{i\in I}$ and $(B_i)_{i\in I},$ we write $A_i\lesssim_d B_i$ to denote there exist a constant $c>0$ (independent of $i\in I$ but possibly depending on $d$) such that $A_i \leqslant cB_i$ holds for every $i\in I$.

\begin{lemma}
    For each $r \in (0, 1)$, $\zeta \in \Sph$ and $z \in \B$, if $\norm{z - r\zeta} \ge \frac{1-r}{4}$ then $$\frac{G(r\zeta, z)}{1-r} \lesssim_d P(z, \zeta).$$
    \label{lem:out-rzeta}
\end{lemma}
\begin{proof}
    Notice that for $z \in \B$ with $r\zeta \ne z$, we have by Lemma \ref{lem:Green-estimate} that
    \begin{equation*}
        \frac{G(r\zeta, z)}{1-r} \lesssim_d \frac{(1+r)(1-\norm{z}^2)}{\norm{r\zeta -z}^{2d}} \lesssim_d \frac{1-\norm{z}^2}{\norm{r\zeta-z}^{2d}}.
    \end{equation*}

    Now, if $z \in \B$ with $\norm{z-r\zeta} \ge \frac{1-r}{4}$ then $4\norm{r\zeta - z} \ge 1-r$. Moreover,
    \begin{align*}
        \norm{\zeta -z} &\le \norm{z-r\zeta} + \norm{r\zeta - \zeta} \\
        &\le \norm{z-r\zeta} + (1-r) \\
        &\le 5 \norm{r\zeta - z}.
    \end{align*}
    Consequently, $\norm{\zeta - z}^{2d} \lesssim_{d} \norm{r\zeta - z}^{2d}$. Hence, 
    \begin{equation*}
        \frac{G(r\zeta, z)}{1-r} \lesssim_d P(z,\zeta).
    \end{equation*}
    This completes the proof of the lemma.
\end{proof}

We state a proposition which will be useful later. We include the normalization in the Green representation formula of \cite[Theorem 1.5.3]{MR2526019}.

\begin{proposition}[Green representation]\label{prop:GreenRep}
Let $\varphi\in C^2(\overline\B)$. Then for every $w\in\B$,
\begin{equation}\label{eq:GreenRep}
\int_{\Sph}\varphi(\eta)P(w,\eta)\dd\sigma(\eta)-\varphi(w)=\int_{\B}G(w,z)\,(\Delta\varphi)(z)\dd V(z).
\end{equation}
\end{proposition}

\begin{proof}
    Let $v_{2d}$ denote the Euclidean volume of $\B$ and let $G_{\R}$ be the Green function for $-\Delta_{\R}$ with respect to the unnormalized Lebesgue measure on $\R^{2d}$. The singular part of $G_{\R}(z,w)$ is $\norm{z-w}^{2-2d}/((2d-2)2d v_{2d})$ for $d\ge 2$ and $(1/(2\pi))\log(1/\abs{z-w})$ for $d=1$. Thus, comparing with \eqref{eq:Green_n_ge_2} and \eqref{eq:Green_n_eq_1} and using the zero boundary values, we have $G=4v_{2d}G_{\R}$ in both cases. Since $\Delta_{\R}=4\Delta$ and the unnormalized volume measure is $v_{2d}\dd V$, the classical Green representation formula yields \eqref{eq:GreenRep}.
\end{proof}

We end this section with a couple of lemmas which will be essential in establishing the local Douglas formula in next section.

\begin{lemma}[Green kernel]\label{lem:Green-normal}
    Fix $\zeta \in \Sph$. Then
    \begin{enumerate}
        \item For every $w \in \B$, 
        \begin{equation*}
            \lim_{r\to 1^{-}} \frac{G(r\zeta, w)}{1-r} = \frac{2}{d} P(w, \zeta).
        \end{equation*}
        Moreover, the above convergence is uniform on $\overline{\B_{R}}:=\left\{ w \in \B : \norm{w} \le R \right\},$ for every $R\in (0,1).$
        \item For each $R \in (0,1)$, there exists $r_R > 0$ and $C_R > 0$ such that 
        \begin{equation*}
            \sup_{r\in (r_R , 1), \norm{w} \le R} \abs{\frac{G(r\zeta, w)}{1-r}} \le C_R.
        \end{equation*}
    \end{enumerate}
\end{lemma}

\begin{proof}
    We first prove the pointwise convergence. To this end, define for $r\in(0,1)$ and $w\in\B$ with $w\ne r\zeta$,
    \begin{equation*}
        \Psi(r,w):=\frac{(1-r^2)(1-\norm{w}^2)}{\norm{r\zeta-w}^2}.
    \end{equation*}
Then, for each fixed $w\in\B$, we have
    \begin{equation}\label{normal der}
    \lim_{r\to1^-}\frac{\Psi(r,w)}{1-r} =2\frac{1-\norm{w}^2}{\norm{\zeta-w}^2}.
    \end{equation}
First let's consider the case $d=1$. By Equation \eqref{eq:alt-green}, we have for $d=1$,
    \begin{equation*}
        \frac{G(r\zeta, w)}{1-r} = \frac{\log(1+ \Psi (r,w))}{\Psi (r,w)} \, \frac{\Psi (r,w)}{1-r}.
    \end{equation*}
    Since $\Psi(r,w) \to 0$ as $r \to 1^{-}$, we have that 
    \begin{equation*}
        \lim_{r\to 1^{-}}\frac{G(r\zeta, w)}{1-r} = 2\frac{1-\norm{w}^2}{\norm{\zeta-w}^2} = 2 P(w, \zeta).
    \end{equation*}
We now consider the case of $d\geqslant 2.$ By Equation \eqref{eq:alt-green}
    \begin{equation*}
        \frac{G(r\zeta,w)}{1-r} =\frac{1-(1+\Psi(r,w))^{1-d}}{d (d-1)\Psi(r,w)} \, \frac{\Psi(r,w)}{1-r}\, \norm{r\zeta-w}^{2-2d}.
    \end{equation*}
Since $\dfrac{1-(1+t)^{1-d}}{(d-1)t} \to 1$ as $t\to 0$ for $d \ge 2$, we have that 
    \begin{equation*}
        \lim_{r\to 1^{-}} \frac{G(r\zeta,w)}{1-r} = \frac{2}{d} P(w, \zeta).
    \end{equation*}
For each $R\in(0,1)$ and $r>(1+R)/2$, we have $\norm{r\zeta-w}\ge (1-R)/2$ for $w\in\overline{\B_R}$. Hence, $\Psi(r,w)\to 0$ uniformly on $\overline{\B_R}$ as $r\to 1^-$, and the convergence in \eqref{normal der} and the convergence of $\norm{r\zeta-w}^{2-2d}$ to $\norm{\zeta-w}^{2-2d}$ are also uniform there. This establishes the uniform convergence in item $(1)$. Item $(2)$ follows immediately since $P(\cdot,\zeta)$ is bounded on $\overline{\B_R}$. \end{proof}

\begin{lemma}\label{lem:IntGreen}
Let $h\ge0$ be a subharmonic function on $\B$, $\zeta \in \Sph$ and $R \in [0,1)$. Define
\begin{equation*}
    \B_{> R} := \{ z\in \B : \norm{z} > R \}.
\end{equation*}
Then for each $r \in ( \frac{1+R}{2},1)$,
\begin{equation}\label{eq:IntGreen}
\frac{1}{1-r}\int_{\B_{> R}} G(r\zeta,z)\,h(z)\,\dd V(z)\lesssim_{d} \int_{\B_{> R}} P(z,\zeta)\,h(z)\,\dd V(z).
\end{equation}
In particular, when $R=0$, we have for each $r\in (1/2,1)$,
\begin{equation}
\frac{1}{1-r}\int_{\B} G(r\zeta,z)\,h(z)\,\dd V(z)\lesssim_{d} \int_{\B} P(z,\zeta)\,h(z)\,\dd V(z).
\end{equation}
\end{lemma}

\begin{proof}
    Define $N:= \{ z\in \B : \norm{z-r\zeta} < \frac{1-r}{4} \}$. Let $B(z,t)$ denote the open ball of radius $t$ centered at $z,$ that is, $B(z,t)= \{w\in \mathbb C^d: \norm{z-w} < t\}.$ It is then easy to see that  $$N \subset B(r\zeta, \frac{1-r}{2}) \subset \B_{> R},\qquad \mbox{whenever,\,\,}  r> \frac{1+R}{2}.$$

    We first split the integral of the left hand side of Equation \eqref{eq:IntGreen} into two parts.

    \begin{align*}
        \frac{1}{1-r}\int_{\B _{> R}} G(r\zeta,z)\,h(z)\,\dd V(z) = \frac{1}{1-r}\int_{N} &G(r\zeta,z)\,h(z)\,\dd V(z) \\ &+ \frac{1}{1-r} \int_{\B_{> R} \setminus N} G(r\zeta,z)\,h(z)\,\dd V(z).
    \end{align*}

    For $z \in \B_{> R} \setminus N$, we have by Lemma \ref{lem:out-rzeta} that
    \begin{equation*}
        \frac{1}{1-r} \int_{\B_{> R} \setminus N} G(r\zeta,z)\,h(z)\,\dd V(z) \lesssim_{d} \int_{\B_{> R} \setminus N} P(z, \zeta) h(z) \dd V (z).
    \end{equation*}

    Before we deal with the other integral, we note the following inequality:
    \begin{equation}
        P(z, \zeta) \gtrsim_d (1-r)^{1-2d}, \qquad z \in B\left(r\zeta, \frac{1-r}{2}\right)
        \label{eq:poisson-bound}
    \end{equation}
    Indeed, if $z \in B(r\zeta, (1-r)/2)$, we have that $\norm{z-\zeta} \le \frac{3}{2} (1-r)$ and $1-\norm{z}^2 \ge (1-r)/2$. Consequently, we have
    $P(z, \zeta) \ge c(d) (1-r)^{1-2d}$ where $c(d) =\frac{1}{2} \left( \frac{2}{3} \right)^{2d}$.

    We deal with the other integral in two different cases, $d \ge 2$ and $d=1$. We deal with $d\ge 2$ case first.

    First, observe that by definition, we have that
    \begin{equation}
        0 \le G(r\zeta, z) \lesssim_{d} \norm{r\zeta - z}^{2-2d}, \qquad z\in \B,\, z\neq r\zeta.
        \label{eq:Green-estimate}
    \end{equation}
    Consequently, we have that 
    \begin{equation*}
        \int_{N} G(r\zeta, z) h(z) \dd V(z) \lesssim_{d} \int_{N} \norm{r\zeta -z}^{2-2d} h(z) \dd V (z).
    \end{equation*}

    For $\rho \in (0, 1-r)$, define 
    \begin{equation*}
        M(\rho) := \int_{\Sph} h(r\zeta + \rho\eta) \dd \sigma (\eta).
    \end{equation*}
    By \cite[Lemma 2.4.4]{MR2526019}, we have that $\rho \mapsto M(\rho)$ is increasing on $(0,1-r)$. It follows by changing into polar coordinates (see \cite[\S 1.4.3]{zbMATH03779725}) and monotonicity of $M$ that
    \begin{equation*}
        \int_{N} \norm{r\zeta-z}^{2-2d} h(z) \dd V(z) = 2d \int_{0}^{(1-r)/4} \rho M(\rho) \dd \rho \lesssim_{d} \left( 1-r \right)^2 M\left( \frac{1-r}{4}\right).
    \end{equation*}
    and 
    \begin{align*}
        \int_{B(r\zeta, (1-r)/2)} h(z) \dd V(z) &= 2d \int_{0}^{(1-r)/2} \rho ^{2d-1} M(\rho) \dd\rho \\ &\ge 2d M\left( \frac{1-r}{4} \right) \int_{(1-r)/4} ^{(1-r)/2} \rho^{2d-1} \dd\rho \\
        &\gtrsim_{d} (1-r)^{2d} M\left( \frac{1-r}{4} \right).
    \end{align*}
    Consequently, we have from the previous inequalities that 
    \begin{equation*}
        \int_{N} G(r\zeta, z) h(z) \dd V(z) \lesssim_{d} (1-r)^{2-2d} \int_{B(r\zeta, (1-r)/2)} h(z) \dd V(z).
    \end{equation*}
    Hence, we have 
    \begin{align*}
        \frac{1}{1-r} \int_{N} G(r\zeta, z) h(z) \dd V(z) &\lesssim_{d} \int_{B(r\zeta, (1-r)/2)} (1-r)^{1-2d} h(z) \dd V(z) \\
        &\lesssim_{d} \int_{\B_{> R}} P(z, \zeta) h(z) \dd V (z)
    \end{align*}
    where the last inequality follows from \eqref{eq:poisson-bound} and the inclusion
$B(r\zeta,(1-r)/2)\subset \B_{>R}$. This completes the proof for $d\ge 2$.

For $d=1$ and $z\in N$, we have $\abs{1-\overline z r\zeta}\le 1-r^2+r\abs{r\zeta-z}\le \frac{9}{4}(1-r)$. Since $\abs{r\zeta-z}<(1-r)/4$, it follows from \eqref{eq:Green_n_eq_1} that
\begin{equation*}
    0\le G(r\zeta, z) \lesssim \log \left( \frac{1-r}{\abs{r\zeta-z}} \right), \qquad z\in N\setminus\{r\zeta\}.
\end{equation*}
With $M$ as above, it follows by changing into polar coordinates and using the monotonicity of $M$ that
\begin{align*}
    \int_N G(r\zeta,z)h(z)\dd V(z) &\lesssim \int_0^{(1-r)/4}\rho\log\left(\frac{1-r}{\rho}\right)M(\rho)\dd\rho \\
    &\lesssim (1-r)^2 M\left(\frac{1-r}{4}\right) \\
    &\lesssim \int_{B(r\zeta,(1-r)/2)}h(z)\dd V(z).
\end{align*}
The last inequality follows from the preceding lower estimate for this integral with $d=1$. Dividing by $1-r$ and using \eqref{eq:poisson-bound}, we obtain
\begin{equation*}
    \frac{1}{1-r}\int_N G(r\zeta,z)h(z)\dd V(z)\lesssim \int_{\B_{>R}}P(z,\zeta)h(z)\dd V(z),
\end{equation*}
which completes the proof for $d=1$.
\end{proof}

\section{Local Dirichlet Space and Local Douglas formula}
In this section we will discuss about several properties of the local Dirichlet space and establish the local Douglas formula for several complex variable.  Let $\mu\in M_+(\overline{\B})$ and decompose $\mu=\mu_1+\mu_2$ with $\mu_1=\mu|_{\B}$ and $\mu_2=\mu|_{\Sph}$. Recall that the weighted Dirichlet integral $D_{\mu}(f)$ of a function $f$ in $\operatorname{Hol}(\B)$ is given by 
\begin{align*}
    D_{\mu}(f)= \frac{1}{d}\int_{\B}\norm{\nabla f(z)}^2U_{\mu}(z)\dd V(z),
\end{align*}
where $U_{\mu}$ is the non negative superharmonic function on $\B$ given by 
\begin{align*}
    U_{\mu}(z) :=  
    \int_{\B} \frac{d\,G(z,\zeta)}{1-\norm{\zeta}^{2}}\, d\mu_1(\zeta) 
    + \int_{\Sph} P(z,\zeta)\, d\mu_2(\zeta),\qquad z\in \B.
\end{align*}
When $\mu=\delta_{\zeta},$ the Dirac delta measure at $\zeta\in \overline{\B},$ the local Dirichlet integral $D_{\delta_{\zeta}}(f),$ in short denoted by $D_{\zeta}(f),$ is then given by 

\begin{align*}
    D_{\zeta}(f):= \begin{cases}
        \displaystyle \frac{1}{1-\norm{\zeta}^2}\int_{\B}\norm{\nabla f(z)}^2G(z,\zeta)\dd V(z), & \mbox{for\,\,} \zeta \in \B,\\
       \displaystyle \frac{1}{d}\int_{\B}\norm{\nabla f(z)}^2P(z,\zeta)\dd V(z), & \mbox{for\,\,} \zeta \in \Sph.
    \end{cases}
\end{align*}
The associated weighted Dirichlet space $\mathscr D(\delta_{\zeta}),$ in short denoted as $\mathscr D(\zeta),$ is called the local Dirichlet space at $\zeta\in \overline{\B}.$ As the following proposition shows, the condition $f\in H^2(\B)$ in the definition of $\mathscr D(\delta_{\zeta})$ is redundant. Thus 
\begin{align*}
    \mathscr D ({\zeta}):= \{ f\in \operatorname{Hol}(\B): D_{\zeta}(f) < \infty \}.
\end{align*}

In the following proposition we establish the relationship between the local Dirichlet space $\mathscr D(\zeta)$ and the Hardy space $H^2(\B)$ of the unit ball $\B.$

\begin{proposition}\label{prop:D-zeta-finite-implies-membership-in-H2}
Suppose $\zeta \in \overline{\B}.$ Then it follows that $\mathscr D(\zeta)\subseteq H^2(\B).$ Moreover, we have $\mathscr D(\zeta)= H^2(\B)$ whenever $\zeta\in \B.$  
\end{proposition}
\begin{proof}
    For $f\in\operatorname{Hol}(\B)$, let $Rf(z):=\sum_{j=1}^d z_j\frac{\partial f}{\partial z_j}(z)$ denote the radial derivative of $f$. It is well known that $f \in H^2 (\B)$ if and only if $\int_{\B} \abs{Rf(z)}^2 (1-\norm{z}^2)\dd V(z) < \infty$. See \cite[Theorem 4.22]{MR2115155} and subsequent note after that.

    Let us consider the case where $\zeta \in \Sph$. Assume that $D_{\zeta} (f) < \infty$. Observe that 
    \begin{align*}
        \int_{\B} \abs{Rf(z)}^2 (1-\norm{z}^2) \dd V(z) &\le \int_{\B} \norm{\nabla f (z)}^2 (1-\norm{z}^2) \dd V (z) \\
        &\lesssim_d \int_{\B} \norm{\nabla f (z)}^2 P(z,\zeta) \dd V(z)
        \lesssim_d D_{\zeta} (f).
    \end{align*}
    The proof is immediate now for this case. Now, assume that $\zeta \in \B$. By Lemma \ref{lem:Green-estimate}, we have
        \begin{align*}
            \int_{\B} \abs{Rf(z)}^2 (1-\norm{z}^2)\,\dd V(z)
            &\le \int_{\B} \norm{\nabla f(z)}^2
            (1-\norm{z}^2)\,\dd V(z) \\
            &\le \frac{d\,4^d}{1-\norm{\zeta}^2}
            \int_{\B} \norm{\nabla f(z)}^2 G(z,\zeta)\,\dd V(z) \\
            &= d\,4^d D_{\zeta}(f)<\infty.
        \end{align*}
    Consequently, $f \in H^2(\B)$. Conversely, if $\zeta\in\B$ and $f\in H^2(\B)$, then by the Hardy--Stein identity in Proposition \ref{prop:hardy-stein} and the inequality $\norm{\eta-\zeta}\ge 1-\norm{\zeta}$ for $\eta\in\Sph$, we have
    \begin{equation*}
        D_\zeta(f)\le \frac{1}{(1-\norm{\zeta})^{2d}}\int_{\Sph}\abs{f^*(\eta)-f(\zeta)}^2\dd\sigma(\eta)<\infty.
    \end{equation*}
    This completes the proof. \end{proof}

The following result is a special case of the Hardy--Stein identity (see \cite[Equation 28]{zbMATH06362123}). We provide a proof for the sake of completeness.

\begin{proposition}[Hardy-Stein identity]\label{prop:hardy-stein}
Let $f\in H^2(\B)$ and $f^*\in L^{2}(\partial\B,\sigma)$ be the boundary value of $f$ determined by the radial limit, that is, $f^*(\eta)=\lim\limits_{r\to 1-} f(r\eta)$ for a.e. $\eta\in \Sph.$ 
Then for every $w\in\B$,
\begin{equation}\label{eq:HS}
\int_{\Sph}|f^*(\eta)-f(w)|^2P(w,\eta)\dd\sigma(\eta)
=\int_{\B}G(w,z)\norm{\nabla f(z)}^2\dd V(z),
\end{equation} Or equivalently, for every $w \in \B,$ 
\begin{equation}\label{eq:LDF for Ball}
            D_{w} (f)= \int_{\Sph}\frac{|f^*(\eta)-f(w)|^2}{\norm{\eta-w}^{2d}}\,\dd\sigma(\eta).
        \end{equation}
\end{proposition}

\begin{proof}
        Suppose that $f$ extends holomorphically to a neighborhood of $\overline\B$. Applying Proposition \ref{prop:GreenRep} to $\varphi=|f|^2$, we obtain
    \begin{equation*}
            \int_{\Sph}|f(\eta)|^2P(w,\eta)\dd\sigma(\eta)-|f(w)|^2
    =\int_{\B}G(w,z)\norm{\nabla f(z)}^2\dd V(z).
    \end{equation*}
Using \eqref{eq:Pnorm} and $f(w)=\int_{\Sph}f(\eta)P(w,\eta)\dd\sigma(\eta)$, we have

\begin{equation*}
    \int_{\Sph}|f(\eta)-f(w)|^2P(w, \eta) \dd\sigma (\eta) =\int_{\Sph}|f (\eta)|^2 P(w, \eta) \dd\sigma (\eta) - |f(w)|^2
\end{equation*}
which yields \eqref{eq:HS}.

Now let $f=P[f^*]\in H^2(\B)$ with $f^*\in L^2(\Sph,\sigma)$. Fix $w\in\B$.
For $0<\rho<1$, define
\begin{equation*}
    f_\rho(z):=f(\rho z),\qquad z\in\B.
\end{equation*}
Consequently, applying the already proved case for $f_{\rho}$, we have
\begin{equation}\label{eq:VE-rho}
\int_{\Sph}|f_\rho(\eta)-f_\rho(w)|^2P(w,\eta)\dd\sigma(\eta)
=
\int_{\B}G(w,z)\norm{\nabla f_\rho(z)}^2\dd V(z).
\end{equation}

First, we show that 
\begin{equation}
    \lim_{\rho\to1^{-}}\int_{\Sph}|f_\rho(\eta)-f_\rho(w)|^2P(w,\eta)\dd\sigma(\eta) = \int_{\Sph}|f^*(\eta)-f(w)|^2P(w,\eta)\dd\sigma(\eta)
    \label{eq:VE-left}
\end{equation}

To prove this, we consider the functions $h_{\rho} (\eta) := f_{\rho} (\eta) - f_{\rho} (w), \eta \in \Sph$ for each $\rho \in (0,1)$ and $h (\eta) := f^* (\eta) - f(w), \eta \in \Sph$. Therefore it is sufficient to show that $h_{\rho} \to h$ in $L^2 (\Sph, P(w, \zeta) \dd\sigma(\zeta))$. First note that for a fixed $w \in \B$, the function $\eta \mapsto P(w, \eta), \eta \in \Sph$ is a continuous function on $\Sph.$  Setting $C_w:=\sup_{\zeta \in \Sph} P(w,\zeta),$ we find that
\begin{align*}
    \int_{\Sph} \abs{h_{\rho} (\zeta) - h(\zeta)}^2 P(w, \zeta) \dd\sigma (\zeta)
    \le  2 \left( C_w\norm{f_{\rho} - f^*}_{L^2 (\Sph)}^2 + \abs{f_\rho (w) - f(w)}^2  \right).
\end{align*}

Since $f\in H^2 (\B)$, we have that $f_{\rho} \to f^*$ in $L^2 (\Sph,\sigma)$ as $\rho \to 1^-$ (see \cite[Theorem 6.7]{MR1805196}).
Hence, the equation \eqref{eq:VE-left} is established.
 
Next, we show that 
\begin{equation}\label{convergence of lap}
    \lim_{\rho \to 1}\int_{\B}G(w,z)\norm{\nabla f_\rho(z)}^2\dd V(z) = \int_{\B} G(w,z) \norm{\nabla f (z)}^2 \dd V(z).
\end{equation}
To this end, we show that $\nabla f_{\rho}$ is Cauchy as $\rho\to1^-$ in $L^2(\B,G(w,z)\dd V(z);\C^d)$. For $r,s\in(0,1)$, applying \eqref{eq:HS} to $f_r-f_s$, which is holomorphic in a neighborhood of $\overline{\B}$, we obtain
\begin{equation*}
    \int_{\B}G(w,z)\norm{\nabla(f_r-f_s)(z)}^2\dd V(z)=\int_{\Sph}\abs{h_r(\eta)-h_s(\eta)}^2P(w,\eta)\dd\sigma(\eta).
\end{equation*}
By the preceding argument, $h_\rho\to h$ in $L^2(\Sph,P(w,\eta)\dd\sigma(\eta))$. Consequently, the family $\nabla f_\rho$ converges in $L^2(\B,G(w,z)\dd V(z);\C^d)$ as $\rho\to1^-$. Since $\nabla f_\rho\to\nabla f$ uniformly on compact subsets of $\B$, the weighted $L^2$ limit is $\nabla f$ (by passing to a subsequence converging almost everywhere with respect to $G(w,z)\dd V(z)$). This proves \eqref{convergence of lap}. Taking limits in \eqref{eq:VE-rho}, we obtain \eqref{eq:HS}, and \eqref{eq:LDF for Ball} follows from the definition of $D_w(f)$. This completes the proof.
\end{proof}
The above proposition, in particular the identity \eqref{eq:LDF for Ball} motivates us to consider the case $w\in \Sph$ which leads us to the local Douglas formula as established by Richter and Sundberg in \cite[Proposition 2.2]{MR1116495} for the case of $d=1.$ The main aim of this section to establish a similar formula for the multivariate case, that is, $d>1.$ In the following proposition, first we will show that for a function $f\in \mathscr D(\zeta),$ where $\zeta\in \Sph,$ the radial limit of $f$ exists at $\zeta.$ 

Before proceeding to the proposition we note down an estimate of the surface area measure of a polar cap in the following lemma which will be useful. The proof of this lemma is skipped; the idea of the proof can be found in \cite[Theorem 2.8.3, Page 93]{MR2526019} where the author considers closed polar caps. Also, see \cite[Equation 6.34]{MR1805196}.

\begin{lemma}[Measure of the polar cap]
\label{lem:Cap}
Fix $\zeta\in \Sph$. Consider the cap $\Gamma_\delta$ defined by  $\Gamma_\delta:=\{\eta\in \Sph:\ \norm{\eta-\zeta}<\delta\}.$ Then 
there exist constants $k(d),K(d)$ such that
\begin{equation*}
    k(d)\,\delta^{2d-1}\le \sigma(\Gamma_\delta)\le K(d)\,\delta^{2d-1}
\qquad (0<\delta<2).
\end{equation*}
\end{lemma}

\begin{proposition}\label{Prop:Radial limit exist}
\label{lem:RadialLimit}
Let $\zeta\in \Sph,$ and $f\in \mathscr D(\zeta).$ Then the radial limit $L:=\lim\limits_{r\to1^{-}}f(r\zeta)$ exists.
\end{proposition}

\begin{proof}
From Proposition \ref{prop:D-zeta-finite-implies-membership-in-H2}, it follows that $f\in H^2(\B).$ Let $f^*$ denote the non tangential boundary limit of $f$ on $\Sph$ (defined almost everywhere [$\sigma$]). For $r\in(0,1)$, we define
\begin{align*}
  A(r) &:=\frac{1}{1-r}\int_{\Sph}|f^*(\eta)-f(r\zeta)|^2P(r\zeta,\eta)\dd\sigma(\eta),\\
  B(r)&:= \frac{1}{1-r}\int_{\B}G(r\zeta,z)\norm{\nabla f(z)}^2\dd V(z).
\end{align*}

We have by Proposition \ref{prop:hardy-stein} that $A(r)=B(r)$ for each $r \in (0,1)$. Define $h(z):=\norm{\nabla f(z)}^2$. Since $f$ is holomorphic, we have that $h$ is subharmonic and nonnegative. 

Applying Lemma \ref{lem:IntGreen}, there is some $C > 0$, 
\begin{equation*}
    B(r)\le C\int_{\B}P(z,\zeta)\norm{\nabla f(z)}^2 \dd V(z)=Cd\,D_\zeta(f)\qquad \left( r\in (1/2, 1) \right)
\end{equation*}

Hence, we have that $M:= \sup_{r\in (1/2,1)} A(r) < \infty$. If $M=0$, then $A(r)=0$ for $r\in(1/2,1)$, and the positivity of $P(r\zeta,\eta)$ implies $f^*(\eta)=f(r\zeta)$ for $\sigma$-almost every $\eta\in\Sph$. Thus $f(r\zeta)$ is constant for $r\in(1/2,1)$ and the radial limit exists. Assume now that $M>0$. We complete the proof by showing that the net $\left( f(r\zeta) \right)_{r\in (0,1)}$ is Cauchy in $\C$ as $r\to1^-$. To this end, fix $\varepsilon > 0$ and select $\delta > 0$ so that $\delta < \min \left\{ \frac{\varepsilon^2 k(d)}{4\cdot 2^{2d} M}, \frac{1}{2}\right\}$ where $k(d)$ is as in Lemma \ref{lem:Cap}. Define $\Gamma_{\delta} = \{\eta \in \Sph : \norm{\eta - \zeta} < \delta \}$ as in Lemma \ref{lem:Cap}. If $r,s > 1-\delta$ and $\eta \in \Gamma_\delta$ then we have $\norm{r\zeta - \eta} < 2\delta$ and $\norm{s\zeta - \eta} < 2\delta$ and furthermore,
\begin{equation*}
    \frac{P(r\zeta, \eta)}{1-r} = \frac{1+r}{\norm{r\zeta - \eta}^{2d}} \ge \frac{1}{\left( 2\delta \right)^{2d}}.
\end{equation*}
It follows that 
\begin{equation*}
    \int_{\Gamma_{\delta}} \abs{f^*(\eta) -f(r\zeta)}^2 \dd\sigma(\eta) \le (2\delta)^{2d} A(r) \le (2\delta)^{2d} M.
\end{equation*}
Likewise, we have that 
\begin{equation*}
    \int_{\Gamma_{\delta}} \abs{f^*(\eta) -f(s\zeta)}^2 \dd\sigma(\eta) \le (2\delta)^{2d} A(s) \le (2\delta)^{2d} M.
\end{equation*}
Integrating the inequality
\begin{equation*}
    \abs{f(r\zeta)-f(s\zeta)}^2\le 2\left( \abs{f^*(\eta) - f(r\zeta)}^2 + \abs{f^*(\eta) - f(s\zeta)} ^2 \right)
\end{equation*} over $\Gamma_\delta$ with respect to $\dd\sigma (\eta)$, we have
\begin{equation*}
    \abs{f(r\zeta) - f(s\zeta)}^2 \le \frac{4 (2\delta)^{2d} M}{\sigma(\Gamma_{\delta})} \le \frac{4 (2\delta)^{2d} M}{k(d) \delta ^{2d-1}} \le \varepsilon ^2.
\end{equation*}
This completes the proof.
\end{proof}

We introduce the following notation of $H_\zeta(g;L)$ for the sake of convenience. 
\begin{definition}\label{def:local}
Let $\zeta\in \overline{\B}$ and $L\in\C$. For a Borel function $g : \Sph \to \C,$  we define
\begin{equation*}
H_\zeta(g;L):=\int_{\Sph}\frac{|g(\eta)-L|^2}{\norm{\eta-\zeta}^{2d}}\dd\sigma(\eta).
\end{equation*}
\end{definition}
For $\zeta\in\Sph$, if there is an $L\in\C$ such that $H_\zeta(g;L)<\infty$, then it must be unique. Indeed, if $L_1\ne L_2$ and both $H_\zeta(g;L_1)$ and $H_\zeta(g;L_2)$ are finite, then
\begin{equation*}
    \abs{L_1-L_2}^2\int_{\Sph}\frac{\dd\sigma(\eta)}{\norm{\eta-\zeta}^{2d}}\le 2H_\zeta(g;L_1)+2H_\zeta(g;L_2).
\end{equation*}
By Lemma \ref{lem:Cap}, the integral on the left is at least $\delta^{-2d}\sigma(\Gamma_\delta)\ge k(d)/\delta$ for $0<\delta<2$. This is a contradiction. Observe that if $f \in H^2 (\B)$ then by Proposition \ref{prop:hardy-stein}, we have  that 
\begin{equation}
    D_{\zeta} (f) = H_\zeta(f^*; f(\zeta)),\qquad \zeta\in\B.
    \label{eq:local-douglas-inside}
\end{equation}

Now we are ready to establish the first main result of this article. 
\begin{proof}[Proof of Theorem \ref{thm:LocalDouglas}]
Let $\zeta\in \Sph.$  
\paragraph{Proof of (a)}
    Let $f\in \mathscr D(\zeta).$ The result then follows immediately in view of Proposition \ref{prop:D-zeta-finite-implies-membership-in-H2} and Proposition \ref{Prop:Radial limit exist}. 

For the proofs of (b) and (c), let $f\in H^2(\B)$ and let $f^*$ denote the non-tangential boundary limit of $f$ on $\Sph$ (defined almost everywhere [$\sigma$]). Define for $r\in (0,1)$, 
    \begin{align}
        A(r) &:= \frac{1}{1-r} \int_{\Sph} \abs{f^*(\eta) - f(r\zeta)}^2 P(r\zeta, \eta) \dd\sigma(\eta), \label{eq:A_r} \\
        B(r) &:= \frac{1}{1-r} \int_{\B} G(r\zeta, z) \norm{\nabla f (z)}^2 \dd V(z). \label{eq:B_r}
    \end{align}
    By Proposition \ref{prop:hardy-stein}, we have that $A(r) = B(r)$ for each $r \in (0,1)$. 
We first prove that 
    \begin{equation}
        \lim_{r\to 1^{-}} B(r) = 2 D_{\zeta} (f) \label{eq:B-tends-D-zeta}
    \end{equation}

    To this end, set $h(z) := \norm{\nabla f (z)} ^2$. By Lemma \ref{lem:Green-normal} and Fatou's lemma,
    \begin{equation*}
        \liminf_{r\to1^-} B(r)\ge \frac{2}{d}\int_{\B}P(z,\zeta)h(z)\dd V(z)=2D_\zeta(f).
    \end{equation*}
    Thus \eqref{eq:B-tends-D-zeta} holds if $D_\zeta(f)=\infty$. Assume now that $D_\zeta(f)<\infty$ and fix $\varepsilon>0$. Since 
    \begin{equation*}
        \int_{\B} P(z, \zeta) h(z) \dd V(z) = d D_{\zeta} (f) < \infty,
    \end{equation*} we choose $R \in (0,1)$ so that 
    \begin{equation}
        T_R (h) := \int_{\{\norm{z} > R\}} P(z, \zeta) h(z) \dd V(z) < \varepsilon.
        \label{eq:T-estimate}
    \end{equation}

We split $B(r) := B_{in} (r; R) + B_{out} (r; R)$ where
\begin{align*}
    B_{in} (r; R) &:= \frac{1}{1-r} \int_{\{ \norm{z} \le R \}} G(r\zeta, z) h(z) \dd V(z) \\ B_{out} (r; R) &:= \frac{1}{1-r} \int_{\{ \norm{z} > R \}} G(r\zeta, z ) h(z) \dd V (z).
\end{align*}

If $r > \frac{1+R}{2}$, we have from Lemma \ref{lem:IntGreen} that \begin{equation}
    B_{out} (r;R) \lesssim_d T_R (h) \lesssim_d \varepsilon 
    \label{eq:B-out-estimate}
\end{equation}

By Lemma \ref{lem:Green-normal}, for the fixed $R \in (0,1)$, the convergence $\frac{G(r\zeta, z)}{1-r} \to \frac{2}{d} P(z, \zeta)$ as $r \to 1^{-}$ is uniform on $K_R := \{ z \in \B : \norm{z} \le R \}$. Moreover, by item $(2)$ of Lemma \ref{lem:Green-normal}, there is some $r_R \in (0,1)$ and $C_R > 0$ such that 
\begin{equation*}
    \sup_{r \in (r_R, 1), z \in K_R} \abs{\frac{G(r\zeta, z)}{1-r}} \le C_R.
\end{equation*}

Since $h \in L^1_{loc} (\B)$, we have that $h \in L^1 (K_R , \dd V)$ and applying the dominated convergence theorem, we get
\begin{equation*}
    \lim_{r\to 1^{-}} B_{in} (r; R) = \lim_{r\to 1^{-}} \int_{K_R} \frac{G(r\zeta, z)}{1-r} h(z) \dd V(z) = \frac{2}{d} \int_{K_R} P(z,\zeta) h(z) \dd V (z).
\end{equation*}

Now, for $r> \frac{1+R}{2}$,
\begin{align*}
    \abs{B(r) - \frac{2}{d}  \int_{\B} P(z, \zeta) h(z) \dd V (z)} & \le \abs{B_{in}(r;R) - \frac{2}{d} \int_{K_R} P(z, \zeta) h(z) \dd V (z)}\\
    &+ B_{out} (r; R) + \frac{2}{d} \int_{\{ \norm{z} \ge R \}} P(z, \zeta) h(z) \dd V(z) \\
    & \le \abs{B_{in} (r; R) - \frac{2}{d} \int_{K_R} P(z, \zeta) h(z) \dd V (z)} \\
    &+ C_d \varepsilon + \frac{2}{d} \varepsilon.
\end{align*}
Note that the last inequality follows from equations \eqref{eq:T-estimate} and \eqref{eq:B-out-estimate}.
Taking $\limsup\limits_{r\to 1^{-}}$, we have 
\begin{equation*}
    \limsup_{r\to 1^{-}} \abs{B(r) - \frac{2}{d}  \int_{\B} P(z, \zeta) h(z) \dd V (z)} \le \left( C_d + \frac{2}{d} \right) \varepsilon
\end{equation*}
Since $\varepsilon > 0$ was arbitrary, we have that $\lim\limits_{r\to 1^{-}} B(r) = 2 D_{\zeta} (f)$.

\paragraph{Proof of (b)} Suppose that the radial limit $f^*(\zeta)=L=\lim\limits_{r\to1^-}f(r\zeta)$ exists. For $\eta \ne \zeta$, we have by \eqref{eq:Poisson-normal} that 
    \begin{equation*}
        \lim_{r\to 1^{-}} \abs{f^*(\eta) - f(r\zeta)}^2 \frac{P(r\zeta, \eta)}{1-r} = \abs{f^*(\eta) - L} ^2 \frac{2}{\norm{\eta - \zeta}^{2d}}.
    \end{equation*}
    It follows by Fatou's lemma that 
    \begin{equation*}
        2 H_{\zeta} (f^*; L) \le \liminf_{r\to 1^{-}} A(r).
    \end{equation*}
Now, since $A(r) = B(r)$ for each $r \in (0,1)$ and $2 H_{\zeta} (f^*; L) \le \liminf\limits_{r\to 1^{-}} A(r)$, we have that 
\begin{equation}\label{ineq1}
H_{\zeta} (f^*; L) \le D_{\zeta}(f).
\end{equation}
For the other inequality, it suffices to assume that $H_\zeta(f^*;L)<\infty$, since otherwise $D_\zeta(f)\le H_\zeta(f^*;L)$ is immediate. Define 
\begin{equation}
    I(r) := \int_{\Sph} \abs{f^*(\eta)- L}^2 \frac{P(r\zeta, \eta)}{1-r} \dd \sigma (\eta) \qquad (r\in (0,1)).
    \label{eq:I_r}
\end{equation}

It is easy to see that $A(r)\le I(r)$ for each $r \in (0,1)$ where $A(r)$ is defined in equation \eqref{eq:A_r}. It immediately follows by the facts that $f(r\zeta) = \int_{\Sph} f^*(\eta) P(r\zeta, \eta) \dd \sigma (\eta)$ and 
\begin{equation*}
    \int_{\Sph} \abs{f^*(\eta) - f(r\zeta)}^2 P(r\zeta, \eta) \dd \sigma (\eta) = \int_{\Sph} \abs{f^*(\eta) - L}^2 P(r\zeta, \eta) \dd\sigma(\eta) - \abs{f(r\zeta) - L}^2.
\end{equation*}

We now show that $\lim_{r\to 1^{-}} I(r) = 2 H_{\zeta} (f^*; L)$. To this end, consider $r > 1/2$. If $\eta \in \Sph$ then 
\begin{align*}
    \norm{r\zeta - \eta} ^2 &= r^2 +1 -2r \Re\left(\ip{\zeta, \eta} \right) \\
    &= (1-r)^2 + r (2-2\Re \left( \langle  \zeta, \eta \rangle\right)) \\
    &= (1-r)^2 + r \norm{\eta -\zeta}^2  \\
    &\ge r \norm{\zeta -\eta}^2.
\end{align*}
As $r> 1/2,$ we also have that 
\begin{equation*}
    \frac{P(r\zeta, \eta)}{1-r} = \frac{1+r}{\norm{r\zeta - \eta}^{2d}} \le \frac{2}{r^{d} \norm{\eta -\zeta}^{2d}} \le \frac{2^{d+1}}{\norm{\eta -\zeta}^{2d}}
\end{equation*} 

Now consider the family of functions $\varphi_r (\eta) = \abs{f^*(\eta) - L}^2 \frac{P(r\zeta , \eta)}{1-r}$ for $r\in (1/2 ,1)$. Observe that by \eqref{eq:Poisson-normal}, $\varphi_r (\eta) \to 2\frac{\abs{f^*(\eta) -  L}^2}{\norm{\eta -\zeta}^{2d}}$ as $r \to 1^{-}$ for each $\eta \ne \zeta$. Moreover, $$\abs{\varphi_r (\eta)} \le 2^{d+1} \frac{\abs{f^*(\eta) - L}^2}{\norm{\eta - \zeta}^{2d}} $$ for each $\eta \in \Sph\setminus\{\zeta\}$ and $r\in (1/2,1)$ and the latter is in $L^1 (\Sph, \dd \sigma)$ since $H_\zeta(f^*;L)<\infty$. Hence, we have by dominated convergence theorem on the family $\left(\varphi_r \right)_{r \in (1/2,1)}$ that $\lim\limits_{r\to 1^{-}} I(r) = 2 H_{\zeta} (f^*; L)$.

Since $B(r)=A(r)\le I(r)$ for each $r\in(0,1)$, it follows from \eqref{eq:B-tends-D-zeta} that
\begin{equation*}
    2D_\zeta(f)=\lim_{r\to1^-}B(r)\le\lim_{r\to1^-}I(r)=2H_\zeta(f^*;L).
\end{equation*}
This together with \eqref{ineq1}, gives us 
\begin{equation*}
            D_{\zeta} (f)= H_\zeta(f^*;L)= \int_{\Sph}\frac{|f^*(\eta)-f^*(\zeta)|^2}{\norm{\eta-\zeta}^{2d}}\,\dd\sigma(\eta).
        \end{equation*}
        
\paragraph{Proof of (c)} By the definition of $D_{r\zeta}(f)$ and $B(r)$, for $0<r<1$ we have
\begin{equation*}
    D_{r\zeta}(f)=\frac{B(r)}{1+r}.
\end{equation*}
Therefore \eqref{eq:B-tends-D-zeta} implies $\lim\limits_{r\to1^-}D_{r\zeta}(f)=D_\zeta(f)$, whether $D_\zeta(f)$ is finite or infinite. This completes the proof of Theorem \ref{thm:LocalDouglas}.
\end{proof}

\section{Weighted Dirichlet space \texorpdfstring{$\mathscr D(\mu)$}{D(mu)}}

Let $\mu\in M_+(\overline{\B})$ and decompose $\mu=\mu_1+\mu_2$ with $\mu_1=\mu|_{\B}$ and $\mu_2=\mu|_{\Sph}$. Recall that for a $f\in \operatorname{Hol}(\B),$ the weighted Dirichlet integral 
$D_{\mu}(f)$ is given by
\begin{align*}
    D_{\mu}(f) &= \frac{1}{d}\int_{\B} \norm{\nabla f (z)}^2 U_{\mu}(z) dV(z)\\
    &= \int_{\B}D_{\zeta}(f)\,d\mu_1(\zeta) + \int_{\Sph}D_{\zeta}(f)\,d\mu_2(\zeta).
\end{align*}
The second equality in the above identity follows from Tonelli's theorem, since the integrands are nonnegative. Recall that for each $\mu\in M_+(\overline{\B}),$ the corresponding weighted Dirichlet space $\mathscr D(\mu)$ is defined by 
\begin{align*}
    \mathscr D(\mu):= \{ f\in H^2(\B): D_{\mu}(f) < \infty\}.
\end{align*}
For $\mu=0,$ we have $\mathscr D(\mu)=H^2(\B).$ If $\mu\in M_+(\overline{\B})\setminus \{0\},$ and $f\in\operatorname{Hol}(\B)$ satisfies $D_{\mu}(f)<\infty,$ then it follows that $D_{\zeta}(f)<\infty$ for $\mu_1$-almost every $\zeta\in \B$ and $D_{\zeta}(f)<\infty$ for $\mu_2$-almost every $\zeta\in \Sph.$ From Proposition \ref{prop:D-zeta-finite-implies-membership-in-H2}, it then follows that $f\in H^2(\B).$ Thus, for nonzero $\mu,$ the condition $f\in H^2(\B)$ in the definition is redundant. In either case we have that 
\begin{align*}
    \mathscr D(\mu)\subset H^2(\B),\qquad \mu\in M_+(\overline{\B}).
\end{align*}
We equip $\mathscr D(\mu)$ with the norm
\begin{align*}
    \norm{f}^2_{\mathscr D(\mu)}:= \norm{f}^2_{H^2(\B)} + D_{\mu}(f),\qquad f\in \mathscr D(\mu).
\end{align*}
This norm is induced by the sum of the Hardy space inner product and the inner product of the gradients with respect to the measure $\frac1d U_\mu(z)\dd V(z)$. To see that $\mathscr D(\mu)$ is complete, let $(f_n)$ be a Cauchy sequence in $\mathscr D(\mu)$. Then $(f_n)$ converges to some $f\in H^2(\B)$ in the Hardy space norm and hence uniformly on compact subsets of $\B$. It follows that $\nabla f_n\to\nabla f$ uniformly on compact subsets of $\B$. By Fatou's lemma,
\begin{equation*}
    D_\mu(f_n-f)\le\liminf_{m\to\infty}D_\mu(f_n-f_m),\qquad n\in\mathbb N.
\end{equation*}
Since $(f_n)$ is Cauchy, the right hand side is finite for sufficiently large $n$ and tends to zero as $n\to\infty$. Since $f_n\in\mathscr D(\mu)$ and $f-f_n\in\mathscr D(\mu)$ for sufficiently large $n$, we obtain $f\in\mathscr D(\mu)$ and $\norm{f_n-f}_{\mathscr D(\mu)}\to0$. Thus $\mathscr D(\mu)$ is a Hilbert space. Moreover, as $H^2(\B)$ is a reproducing kernel Hilbert space and $\norm{f}_{H^2(\B)}\le\norm{f}_{\mathscr D(\mu)}$, it follows that $\mathscr D(\mu)$ is also a reproducing kernel Hilbert space.

For $f\in H^2(\B)$, we take a Borel representative of $f^*$ on $\Sph$ which agrees with the radial limit of $f$ at every point where that limit exists. Such a representative is obtained by taking the pointwise limit of $f(r_n\zeta)$ along a fixed sequence $r_n\uparrow1$ where it exists and assigning the value zero elsewhere. This agrees $\sigma$-almost everywhere with the boundary value function of $f$. In particular, when integrating $f^*$ with respect to $\mu_2$, which need not be absolutely continuous with respect to $\sigma$, we use the radial limits at the points where they exist. 

 In the following theorem, we show that $z_j$ is a multiplier for $\mathscr D(\mu),$  that is, $z_jf\in \mathscr D(\mu)$ whenever $f\in \mathscr D(\mu),$ for each $j=1,2,\ldots, d$, answering \cite[Question 1.2 (a)]{MR4137699} in the affirmative.

    \begin{theorem}\label{boundedness of z_j}
        Let $\mu\in M_+(\overline{\B})$ and decompose $\mu=\mu_1+\mu_2$ with $\mu_1=\mu|_{\B}$ and $\mu_2=\mu|_{\Sph}.$ Let $f \in \mathscr D(\mu).$ Then the following statements hold:
        \begin{enumerate}
            \item The radial limit $\lim \limits_{r\to 1-}f(r\zeta)= f^*(\zeta)$ exists for $\mu_2$-almost every $\zeta \in \Sph$.
            \item $f \in L^2(\mu_1)$ and $f^* \in L^2(\mu_2)$. Moreover, there exists a constant $C>0$, depending only on $d$, $\mu_1(\B)$ and $\mu_2(\Sph)$, such that
            \begin{equation*}
                \norm{f}_{L^2(\mu_1)}^2+\norm{f^*}_{L^2(\mu_2)}^2 \le C \norm{f}^2_{\mathscr D(\mu)}.
            \end{equation*}
            \item $z_jf \in \mathscr D(\mu)$ for each $j=1,2,\ldots,d$, and
            \begin{equation*}
                \sum_{j=1}^{d}\norm{z_jf}_{\mathscr D(\mu)}^2 =\norm{f}_{\mathscr D(\mu)}^2 +\int_{\B}\abs{f(\zeta)}^2\,\dd\mu_1(\zeta) +\int_{\Sph}\abs{f^*(\zeta)}^2\,\dd\mu_2(\zeta).
            \end{equation*}
        \end{enumerate}
        In particular, each coordinate function $z_j$ is a multiplier for $\mathscr D(\mu).$
    \end{theorem}

    \begin{proof}
    Let $f \in \mathscr D(\mu)$. Since $\int_{\Sph}D_{\zeta}(f)\,\dd\mu_2(\zeta)<\infty$,
    we have $D_{\zeta}(f)<\infty$ for $\mu_2$-almost every $\zeta \in \Sph$. It follows by Proposition \ref{Prop:Radial limit exist} that the radial limit $\lim _{r\to 1^{-}}f(r\zeta)= f^*(\zeta)$ exists at each such point. Thus $f^*$ is determined $\mu_2$-almost everywhere by the radial limits, independently of the choice of the sequence in the definition of the representative. This proves item $(1)$.
    
    For item $(2)$, fix $\zeta\in\Sph$ with $D_\zeta(f)<\infty$. Using the identity
    \begin{equation*}
        f(0)=\int_{\Sph}f^*(\eta)\,\dd\sigma(\eta),
    \end{equation*}
    we obtain by Cauchy--Schwarz and Theorem \ref{thm:LocalDouglas} that
    \begin{align*}
        \abs{f^*(\zeta)-f(0)}^2 &=\abs{\int_{\Sph}(f^*(\zeta)-f^*(\eta))\,\dd\sigma(\eta)}^2 \\
        &\le \left(\int_{\Sph}\frac{\abs{f^*(\eta)-f^*(\zeta)}^2}{\norm{\eta-\zeta}^{2d}}\,\dd\sigma(\eta)\right)\left(\int_{\Sph}\norm{\eta-\zeta}^{2d}\,\dd\sigma(\eta)\right) \\
        &\le 4^d D_{\zeta}(f).
    \end{align*}
    Consequently, we have
    \begin{equation*}
        \abs{f^*(\zeta)}^2 \le 2\norm{f}_{H^2(\B)}^2+2\cdot4^d D_{\zeta}(f).
    \end{equation*}
    Integrating with respect to $\mu_2$, we obtain
    \begin{equation*}
        \int_{\Sph}\abs{f^*(\zeta)}^2\,\dd\mu_2(\zeta) \le 2\mu_2(\Sph)\norm{f}_{H^2(\B)}^2 +2\cdot4^d\int_{\Sph}D_{\zeta}(f)\,\dd\mu_2(\zeta).
    \end{equation*}
    
    Similarly, for $\zeta \in \B$, Equation \eqref{eq:local-douglas-inside} gives
    \begin{equation*}
        D_{\zeta}(f) =\int_{\Sph}\frac{\abs{f^*(\eta)-f(\zeta)}^2}{\norm{\eta-\zeta}^{2d}}\,\dd\sigma(\eta).
    \end{equation*}
    The same application of Cauchy--Schwarz shows that
    \begin{equation*}
        \abs{f(\zeta)}^2 \le 2\norm{f}_{H^2(\B)}^2+2\cdot4^d D_{\zeta}(f).
    \end{equation*}
    Integrating with respect to $\mu_1$, we have
    \begin{equation*}
        \int_{\B}\abs{f(\zeta)}^2\,\dd\mu_1(\zeta) \le 2\mu_1(\B)\norm{f}_{H^2(\B)}^2 +2\cdot4^d\int_{\B}D_{\zeta}(f)\,\dd\mu_1(\zeta).
    \end{equation*}
    Combining the above estimates, we obtain item $(2)$.
    
    We now prove item $(3)$. For $g \in H^2(\B)$ and $w \in \B$, the Poisson representation and Equation \eqref{eq:local-douglas-inside} yield
    \begin{equation*}
        D_w(g) =\frac{1}{1-\norm{w}^2}\left(\int_{\Sph}\abs{g^*(\eta)}^2P(w,\eta)\,\dd\sigma(\eta)-\abs{g(w)}^2\right).
    \end{equation*}
    Observe that $z_jf \in H^2(\B)$ for each $j=1,2,\ldots,d$, and $(z_jf)^*(\eta)=\eta_jf^*(\eta)$ for $\sigma$-almost every $\eta \in \Sph$. Since $\sum_{j=1}^{d}\abs{\eta_j}^2=1$ on $\Sph$, it follows that
    \begin{align*}
        \sum_{j=1}^{d}D_w(z_jf) &=\frac{1}{1-\norm{w}^2}\left(\int_{\Sph}\abs{f^*(\eta)}^2P(w,\eta)\,\dd\sigma(\eta)-\norm{w}^2\abs{f(w)}^2\right) \\
        &=D_w(f)+\abs{f(w)}^2.
    \end{align*}
    
Next, fix $\zeta \in \Sph$ such that $D_{\zeta}(f)<\infty$. Taking $w=r\zeta$ in the preceding identity and letting $r\to1^{-}$, we obtain by item $(c)$ of Theorem \ref{thm:LocalDouglas} that
\begin{equation*}
    \sum_{j=1}^{d}D_{\zeta}(z_jf) =D_{\zeta}(f)+\abs{f^*(\zeta)}^2.
\end{equation*}
We remark that this application of Theorem \ref{thm:LocalDouglas} only requires $z_jf \in H^2(\B)$; the local Dirichlet integrals are initially allowed to take the value $+\infty$.

Integrating the interior identity with respect to $\mu_1$ and the boundary identity with respect to $\mu_2$, we get
\begin{equation*}
    \sum_{j=1}^{d}D_{\mu}(z_jf) =D_{\mu}(f) +\int_{\B}\abs{f(\zeta)}^2\,\dd\mu_1(\zeta) +\int_{\Sph}\abs{f^*(\zeta)}^2\,\dd\mu_2(\zeta).
\end{equation*}
By item $(2)$, the right hand side is finite. Hence, $z_jf \in \mathscr D(\mu)$ for each $j=1,2,\ldots,d$. Moreover,
\begin{equation*}
    \sum_{j=1}^{d}\norm{z_jf}_{H^2(\B)}^2 =\int_{\Sph}\sum_{j=1}^{d}\abs{\eta_j}^2\abs{f^*(\eta)}^2\,\dd\sigma(\eta) =\norm{f}_{H^2(\B)}^2.
\end{equation*}
Adding the last two identities proves item $(3)$. Items $(2)$ and $(3)$ also show that each coordinate multiplication operator is bounded on $\mathscr D(\mu)$. This completes the proof.
 \end{proof}

 We conclude this section with a discussion of radial dilations in $\mathscr D(\mu)$ and the density of polynomials. For $f\in\operatorname{Hol}(\B)$ and $\rho\in(0,1)$, define $f_\rho(z):=f(\rho z)$ for $z\in\B$. We denote $\B_{<\rho}:=\{w\in\B:\norm{w}<\rho\}$. We first establish two preparatory lemmas. The proof of the first lemma is similar to that of Lemma \ref{lem:IntGreen}.

\begin{lemma}\label{lem:IntGreenDilation}
    Let $h\ge 0$ be a subharmonic function on $\B$, $\zeta\in\B$ and $\rho\in(0,1)$. Then
    \begin{equation*}
        \rho^2\int_{\B}h(\rho z)\frac{G(z,\zeta)}{1-\norm{\zeta}^2}\dd V(z)\lesssim_d\int_{\B}h(z)\frac{G(z,\zeta)}{1-\norm{\zeta}^2}\dd V(z).
    \end{equation*}
\end{lemma}

\begin{proof}
        For $w,a\in\B_{<\rho}$ with $w\ne a$, define
    \begin{equation*}
        G_\rho(w,a):=\rho^{2-2d}G(w/\rho,a/\rho).
    \end{equation*}
    Set $a=\rho\zeta$, $R=1-\norm{a}$ and $\beta=1-\norm{\zeta}^2$. Changing variables, we have
    \begin{equation*}
        \rho^2\int_{\B}h(\rho z)G(z,\zeta)\dd V(z)=\int_{\B_{<\rho}}h(w)G_\rho(w,a)\dd V(w).
    \end{equation*}
    Moreover, the integral representation in the proof of Lemma \ref{lem:Green-estimate}, followed by the substitution $u=\rho^2t$, gives
    \begin{align*}
        G_\rho(w,a) &=\frac{\rho^{2-2d}}d\int_0^{(1-\norm{w}^2/\rho^2)\beta}\left(\frac{\norm{w-a}^2}{\rho^2}+t\right)^{-d}\dd t\\
        &=\frac1d\int_0^{(\rho^2-\norm{w}^2)\beta}\big(\norm{w-a}^2+u\big)^{-d}\dd u.
    \end{align*}
    
    Define $N:=\{w\in\B_{<\rho}:\norm{w-a}<R/4\}$. We split the integral over $\B_{<\rho}$ into the integrals over $N$ and $\B_{<\rho}\setminus N$.
    
    We deal with the second integral first. Observe that $\norm{\zeta-a}=(1-\rho)\norm{\zeta}\le R$. Thus, for $w\in\B_{<\rho}\setminus N$, we have
    \begin{equation*}
        \norm{w-\zeta}\le\norm{w-a}+\norm{a-\zeta}\le5\norm{w-a}.
    \end{equation*}
    Since $\rho^2-\norm{w}^2\le1-\norm{w}^2$, it follows that
    \begin{align*}
        G_\rho(w,a) &\le\frac{5^{2d}}d\int_0^{(1-\norm{w}^2)\beta}\big(\norm{w-\zeta}^2+u\big)^{-d}\dd u\\
        &=5^{2d}G(w,\zeta).
    \end{align*}
    Consequently,
    \begin{equation*}
        \int_{\B_{<\rho}\setminus N}h(w)G_\rho(w,a)\dd V(w)\lesssim_d\int_{\B}h(w)G(w,\zeta)\dd V(w).
    \end{equation*}

    To deal with the first integral, we first show that
    \begin{equation*}
        G_\rho(w,a)\lesssim_d\beta\norm{w-a}^{1-2d},\qquad w\in\B_{<\rho}\setminus\{a\}.
    \end{equation*}
    Put $r=\norm{w-a}$. Since $\norm{a}=\rho\norm{\zeta}$, we have
    \begin{equation*}
        \rho^2-\norm{w}^2\le\rho^2-\norm{a}^2+2\norm{a}r\le\beta+2r.
    \end{equation*}
    For $d\ge2$, the integral representation gives
    \begin{equation*}
        G_\rho(w,a)\lesssim_d\min\big\{r^{2-2d},(\beta^2+2\beta r)r^{-2d}\big\}\lesssim_d\beta r^{1-2d},
    \end{equation*}
    where the last inequality follows by considering $r\le\beta$ and $r>\beta$ separately. For $d=1$, we have
    \begin{equation*}
        G_\rho(w,a)\le\log\left(1+\frac{\beta^2+2\beta r}{r^2}\right)=2\log\left(1+\frac{\beta}{r}\right)\le\frac{2\beta}{r}.
    \end{equation*}
    This proves the desired estimate.

    Next, we claim that
    \begin{equation*}
        G(w,\zeta)\gtrsim_d\beta R^{1-2d},\qquad w\in B(a,R/2)\setminus\{\zeta\}.
    \end{equation*}
    Indeed, $\beta\le2(1-\norm{\zeta})\le2R$. For $w\in B(a,R/2)$, we also have
    \begin{equation*}
        \norm{w-\zeta}\le\frac{3R}{2},\qquad \frac R2\le1-\norm{w}^2\le3R.
    \end{equation*}
    Consequently,
    \begin{equation*}
        \norm{w-\zeta}^2+(1-\norm{w}^2)\beta\le9R^2.
    \end{equation*}
    Using the integral representation once again, we obtain
    \begin{equation*}
        G(w,\zeta)=\frac1d\int_0^{(1-\norm{w}^2)\beta}\big(\norm{w-\zeta}^2+u\big)^{-d}\dd u\ge\frac{\beta R}{2d(9R^2)^d}.
    \end{equation*}

    For $0<r<R$, define
    \begin{equation*}
        M(r):=\int_{\Sph}h(a+r\eta)\dd\sigma(\eta).
    \end{equation*}
    By \cite[Lemma 2.4.4]{MR2526019}, the function $M$ is increasing. Changing into polar coordinates and using the preceding upper estimate, we have
    \begin{align*}
        \int_Nh(w)G_\rho(w,a)\dd V(w) &\lesssim_d\beta\int_{B(a,R/4)}h(w)\norm{w-a}^{1-2d}\dd V(w)\\
        &=2d\beta\int_0^{R/4}M(r)\dd r\\
        &\lesssim_d\beta R M(R/4).
    \end{align*}
    On the other hand,
    \begin{align*}
        \int_{B(a,R/2)}h(w)\dd V(w) &=2d\int_0^{R/2}r^{2d-1}M(r)\dd r\\
        &\ge2dM(R/4)\int_{R/4}^{R/2}r^{2d-1}\dd r\\
        &\gtrsim_d R^{2d}M(R/4).
    \end{align*}
    It follows from the lower estimate for $G(w,\zeta)$ that
    \begin{align*}
        \int_Nh(w)G_\rho(w,a)\dd V(w) &\lesssim_d\beta R^{1-2d}\int_{B(a,R/2)}h(w)\dd V(w)\\
        &\lesssim_d\int_{B(a,R/2)}h(w)G(w,\zeta)\dd V(w)\\
        &\le\int_{\B}h(w)G(w,\zeta)\dd V(w).
    \end{align*}
    Combining the estimates for the two integrals and dividing by $1-\norm{\zeta}^2$ completes the proof.
\end{proof}

\begin{lemma}\label{lem:IntPoisson}
    Let $h\ge0$ be a subharmonic function on $\B$, $\zeta\in\Sph$ and $\rho\in(0,1)$. Then
    \begin{equation*}
        \int_{\B_{<\rho}}h(w)\frac{\rho^2-\norm{w}^2}{\norm{w-\rho\zeta}^{2d}}\dd V(w)\lesssim_d\int_{\B}h(w)P(w,\zeta)\dd V(w).
    \end{equation*}
\end{lemma}

\begin{proof}
    We may assume that $\int_{\B}h(w)P(w,\zeta)\dd V(w)<\infty$, since otherwise there is nothing to prove. Applying Lemma \ref{lem:IntGreenDilation} at $r\zeta$, where $r\in(0,1)$, we obtain
    \begin{equation*}
        \rho^2\int_{\B}h(\rho w)\frac{G(w,r\zeta)}{1-r^2}\dd V(w)\le C_d\int_{\B}h(w)\frac{G(w,r\zeta)}{1-r^2}\dd V(w),
    \end{equation*}
    where $C_d$ depends only on $d$.

    We first show that
    \begin{equation*}
        \lim_{r\to1^-}\int_{\B}h(w)\frac{G(w,r\zeta)}{1-r^2}\dd V(w)=\frac1d\int_{\B}h(w)P(w,\zeta)\dd V(w).
    \end{equation*}
    Fix $R\in(0,1)$. By Lemma \ref{lem:Green-normal} and the symmetry of $G$, the functions $G(\cdot,r\zeta)/(1-r^2)$ converge uniformly to $P(\cdot,\zeta)/d$ on $\{w:\norm{w}\le R\}$. Since $h$ is locally integrable, it follows that
    \begin{equation*}
        \lim_{r\to1^-}\int_{\B_{<R}}h(w)\frac{G(w,r\zeta)}{1-r^2}\dd V(w)=\frac1d\int_{\B_{<R}}h(w)P(w,\zeta)\dd V(w).
    \end{equation*}
    Moreover, Lemma \ref{lem:IntGreen} gives, for $r>(1+R)/2$,
    \begin{equation*}
        \int_{\B_{>R}}h(w)\frac{G(w,r\zeta)}{1-r^2}\dd V(w)\lesssim_d\int_{\B_{>R}}h(w)P(w,\zeta)\dd V(w).
    \end{equation*}
    The right-hand side tends to zero as $R\to1^-$. Combining the last two observations proves the asserted convergence.

    By Lemma \ref{lem:Green-normal}, we also have
    \begin{equation*}
        \lim_{r\to1^-}\frac{G(w,r\zeta)}{1-r^2}=\frac1dP(w,\zeta),\qquad w\in\B.
    \end{equation*}
    Thus, an application of Fatou's lemma yields
    \begin{align*}
        \frac{\rho^2}{d}\int_{\B}h(\rho w)P(w,\zeta)\dd V(w) &\le\liminf_{r\to1^-}\rho^2\int_{\B}h(\rho w)\frac{G(w,r\zeta)}{1-r^2}\dd V(w)\\
        &\le\frac{C_d}{d}\int_{\B}h(w)P(w,\zeta)\dd V(w).
    \end{align*}
    Finally, changing variables gives
    \begin{equation*}
        \rho^2\int_{\B}h(\rho z)P(z,\zeta)\dd V(z)=\int_{\B_{<\rho}}h(w)\frac{\rho^2-\norm{w}^2}{\norm{w-\rho\zeta}^{2d}}\dd V(w).
    \end{equation*}
    This completes the proof.
\end{proof}

\begin{proposition}\label{prop:dilate-estimate}
    Let $f\in\operatorname{Hol}(\B)$, $\rho\in(0,1)$ and $\zeta\in\overline{\B}$. Then
    \begin{equation*}
        D_\zeta(f_\rho)\lesssim_d D_\zeta(f).
    \end{equation*}
    Consequently, for every $\mu\in M_+(\overline{\B})$, we have
    \begin{equation*}
        D_\mu(f_\rho)\lesssim_d D_\mu(f).
    \end{equation*}
\end{proposition}

\begin{proof}
    First, observe that $h:=\norm{\nabla f}^2$ is nonnegative and subharmonic on $\B$, and $\nabla f_\rho(z)=\rho\nabla f(\rho z)$. If $\zeta\in\B$, then Lemma \ref{lem:IntGreenDilation} gives
    \begin{align*}
        D_\zeta(f_\rho) &=\rho^2\int_{\B}\norm{\nabla f(\rho z)}^2\frac{G(z,\zeta)}{1-\norm{\zeta}^2}\dd V(z)\\
        &\lesssim_d\int_{\B}\norm{\nabla f(z)}^2\frac{G(z,\zeta)}{1-\norm{\zeta}^2}\dd V(z)\\
        &=D_\zeta(f).
    \end{align*}
    If $\zeta\in\Sph$, changing variables and applying Lemma \ref{lem:IntPoisson}, we obtain
    \begin{align*}
        D_\zeta(f_\rho) &=\frac{\rho^2}{d}\int_{\B}\norm{\nabla f(\rho z)}^2P(z,\zeta)\dd V(z)\\
        &=\frac{1}{d}\int_{\B_{<\rho}}\norm{\nabla f(w)}^2\frac{\rho^2-\norm{w}^2}{\norm{w-\rho\zeta}^{2d}}\dd V(w)\\
        &\lesssim_d\frac{1}{d}\int_{\B}\norm{\nabla f(w)}^2P(w,\zeta)\dd V(w)\\
        &=D_\zeta(f).
    \end{align*}
    The second assertion follows by integrating the local estimate with respect to $\mu$.
\end{proof}

\begin{proposition}\label{prop:polynomial-density}
    Let $\mu\in M_+(\overline{\B})$. Then polynomials are dense in $\mathscr D(\mu)$.
\end{proposition}

\begin{proof}
    Let $f\in\mathscr D(\mu)$. By Proposition \ref{prop:dilate-estimate} and the contractivity of radial dilations on $H^2(\B)$, the family $\{f_\rho:0<\rho<1\}$ is bounded in $\mathscr D(\mu)$. Choose a sequence $\rho_n\uparrow1$. By reflexivity of $\mathscr D(\mu)$, passing to a subsequence if necessary, we may assume that $f_{\rho_n}$ converges weakly to some $g\in\mathscr D(\mu)$. Since point evaluations are continuous on $\mathscr D(\mu)$ and $f_{\rho_n}(z)\to f(z)$ for every $z\in\B$, we have $g=f$.

    For each fixed $\rho\in(0,1)$, the function $f_\rho$ is holomorphic in a neighbourhood of $\overline{\B}$. Hence, its Taylor polynomials and their first derivatives converge uniformly on $\overline{\B}$. Moreover, $U_\mu$ is integrable on $\B$. Indeed, applying Proposition \ref{prop:GreenRep} to $\varphi(z)=\norm{z}^2$ gives
    \begin{equation*}
        \int_{\B}G(z,\zeta)\dd V(z)=\frac{1-\norm{\zeta}^2}{d},\qquad \zeta\in\B,
    \end{equation*}
    while the mean value property gives $\int_{\B}P(z,\zeta)\dd V(z)=1$ for $\zeta\in\Sph$. Therefore, by Tonelli's theorem,
    \begin{equation*}
        \int_{\B}U_\mu(z)\dd V(z)=\mu(\B)+\mu(\Sph)<\infty.
    \end{equation*}
    It follows that the Taylor polynomials of $f_\rho$ converge to $f_\rho$ in $\mathscr D(\mu)$. Thus, every $f_\rho$ belongs to the norm closure of the polynomials. Since this closed linear subspace is weakly closed, it also contains $f$. This completes the proof.
\end{proof}

As a consequence of Proposition \ref{prop:dilate-estimate} and the density of polynomials, we also have
\begin{equation*}
    \lim_{\rho\to1^-}\norm{f_\rho-f}_{\mathscr D(\mu)}=0,\qquad f\in\mathscr D(\mu).
\end{equation*}
Indeed, by Proposition \ref{prop:dilate-estimate} and the contractivity of radial dilations on $H^2(\B)$, there exists $C_d>0$ such that $\norm{f_\rho}_{\mathscr D(\mu)}\le C_d\norm{f}_{\mathscr D(\mu)}$ for each $\rho\in(0,1)$. For every polynomial $p$, we have $\norm{p_\rho-p}_{\mathscr D(\mu)}\to0$ as $\rho\to1^-$, since $p_\rho\to p$ and $\nabla p_\rho\to\nabla p$ uniformly on $\overline{\B}$ and $U_\mu$ is integrable. Therefore,
\begin{equation*}
    \norm{f_\rho-f}_{\mathscr D(\mu)}\le (C_d+1)\norm{f-p}_{\mathscr D(\mu)}+\norm{p_\rho-p}_{\mathscr D(\mu)}.
\end{equation*}
Taking the limit superior as $\rho\to1^-$ and using the density of polynomials yields the claimed convergence.

\section{\texorpdfstring{$M_z$}{Mz} is jointly completely hyperexpansive}
Let $\mu\in M_+(\overline{\B}).$ From Theorem \ref{boundedness of z_j}, we have that $z_j$ is a multiplier for $\mathscr D(\mu)$ for each $j=1,\ldots,d.$ Since $\mathscr D(\mu)$ is reproducing kernel Hilbert space on $\B,$ by an application of closed graph theorem it follows that $M_{z_j}$ is a bounded  operator on $\mathscr D(\mu)$ for each $j=1,\ldots,d.$ In this section we derive some properties of the commuting tuple $M_z=(M_{z_1},\ldots,M_{z_d})$ of bounded operator on  $\mathscr D(\mu).$

 For a commuting $d-$tuple $T=(T_1, \ldots, T_d)$ on a Hilbert space $\calH$ and $X \in \calB (\calH)$, we define
\begin{equation*}
    Q_T (X) := \sum_{j=1}^{d} T_j ^{*} X T_j
\end{equation*}
and we inductively define
\begin{align*}
    Q_{T}^{0} (X) &=X, \\
    Q_{T}^{n+1} (X) &= Q_{T} (Q_T ^{n} (X)), \qquad n \ge 0.
\end{align*}
For $q \ge 1$, we set
\begin{equation*}
    B_q (Q_T) = \sum_{s=0}^{q} (-1)^{s} \binom{q}{s} Q_T ^{s} (I).
\end{equation*}
Following \cite[Sec.4]{chavan2012operators}, we call $T$ a \textit{jointly (spherical) completely hyperexpansive} if
\begin{equation*}
    B_q (Q_T) \le 0, \qquad q\ge1,
\end{equation*}
and a \textit{joint (spherical) m-isometry} if
\begin{equation*}
    B_m(Q_{T}) = 0.
\end{equation*}
Jointly completely hyperexpansive operators for the case of $d=1$ was also known as Operator of Dirichlet type in the work of \cite[Ch. IV]{1993multiplication} where Aleman established that $M_z$ on $\mathscr D(\mu)$ serves as a model for cyclic, analytic and completely hyperexpansive operator for the case $d=1,$ see \cite[Ch IV, Theorem 2.5]{1993multiplication}.
The notion of completely hyperexpansive operators and their properties were independently studied in  \cite{athavale1996completely} for the case of $d=1.$ We refer the readers to \cite{zbMATH06654633} and references therein for several properties of jointly completely hyperexpansive operators for the case of  $d\geqslant 1.$

The joint $m$-isometric operator for the case of $d=1,$ was introduced by Agler in \cite{agler1990disconjugacy} and it was later studied extensively by Agler and Stankus in a series of paper  \cite{agler1995m1,agler1995m2,agler1996m3}. In \cite[Theorem 5.1]{Richter91}, Richter showed that the operator $M_z$ on $\mathscr D(\mu)$ serves as model for every cyclic analytic $2$-isometry, where $\mu$ is supported on $\Sph$ for $d=1.$ 

Now we want to establish that the commuting tuple $M_z$ on $\mathscr D(\mu)$ is jointly cyclic, analytic, and jointly completely hyperexpansive for each $\mu\in M_+(\overline{\B}).$ Moreover $M_z$ is joint $2$-isometry if and only if $\mu$ is supported on $\Sph.$ Thus our results extends \cite[Theorem 3.7]{Richter91} and \cite[Ch IV, Theorem 1.10]{1993multiplication} in appropriate sense from one complex variable to several complex variable. 

Before we proceed, let's recall the notion of analytic and jointly cyclic for a commuting tuple of operator. Let $T=(T_1, \ldots, T_d)$ be a commuting $d-$tuple of bounded operators on a Hilbert space $\calH$ and $\mathcal E \subset \calH.$ We say $T$ admits $\mathcal E$ as a joint cyclic subspace if 
\begin{align*}
    \bigvee \{ T^{\alpha}\mathcal E: \alpha\in \mathbb Z_{\geqslant 0}^d\} =\calH.
\end{align*}
A tuple $T=(T_1, \ldots, T_d)$ is called jointly cyclic if there exist an one dimensional subspace $\mathcal E$ such that $T$ admits $\mathcal E$ as a joint cyclic subspace.

For $n\in \mathbb{Z}_{\ge 0}$, set 
\begin{equation*}
    \calH_n(\mathbf T) := \sum_{|\alpha|=n}\mathbf{T}^\alpha\calH \qquad \text{ and } \qquad \calH_\infty(\mathbf T) :=\bigcap_{n\ge0}\calH_n(\mathbf T).
\end{equation*}

Following \cite[Pg 56]{MR3830213}, we say that $\mathbf T$ is \textit{analytic} if $\calH_{\infty} (\mathbf{T}) = \{ 0\}$. 

\begin{proof}[Proof of Theorem \ref{m exp}]
  By Proposition \ref{prop:polynomial-density}, the constant function $1$ is jointly cyclic for $M_z$. Every function in $\calH_n(M_z)$ vanishes to order at least $n$ at the origin. Hence $\calH_\infty(M_z)=\{0\}$, proving analyticity. Now, let $\mu\in M_+(\overline{\B})$ and decompose $\mu=\mu_1+\mu_2$ with $\mu_1=\mu|_{\B}$ and $\mu_2=\mu|_{\Sph}.$ Let $f\in \mathscr D(\mu).$  Note that from Theorem \ref{boundedness of z_j}, we have that the radial limit $\lim_{r\to 1^{-}}f(r\zeta)= f^*(\zeta)$ exists for $\mu_2$-almost every $\zeta \in \Sph$ and 
    \begin{equation}\label{eq:diff-identity}
        \sum_{j=1}^{d} \norm{z_j f}_{\mathscr D(\mu)}^2 = \norm{f}_{\mathscr D(\mu)}^2 + \int_{\B} \abs{f(\zeta)}^2 \, d\mu_1 (\zeta) + \int_{\Sph} \abs{f^{*} (\zeta)}^2 \, d\mu_2 (\zeta).
    \end{equation}
Define a sequence
    \begin{equation*}
        \varphi_f (n) := \ip{Q_{M_z}^{n}(I) f,f}, \qquad n \in \Z_{\ge 0}.
    \end{equation*}
    It follows by definition (see also \cite[Pg. 1011]{zbMATH06654633}) that 
    \begin{equation*}
        \varphi_f (n) = \sum_{\abs{\alpha} =n} \frac{n!}{\alpha!} \norm{z^{\alpha} f}_{\mathscr D(\mu)} ^2, \qquad n \ge 0.
    \end{equation*}
    Moreover, it follows that 
    \begin{equation}\label{eq:varphi-f-n+1}
        \varphi_f (n+1) = \sum_{j=1}^{d} \sum_{\abs{\beta}=n} \frac{n!}{\beta!} \norm{z^{\beta+e_j} f}^2_{\mathscr D(\mu)}, \qquad n \ge 0.
    \end{equation}

    Replacing $f$ by $z^{\beta} f$, multiplying both sides by $\frac{n!}{\beta!}$ in Equation \ref{eq:diff-identity} and using Equation \ref{eq:varphi-f-n+1}, we get
    \begin{equation*}
        \varphi_f (n+1) = \varphi_f (n) + \int_{\B} \norm{\zeta}^{2n} \abs{f(\zeta)}^2 \, d\mu_1 (\zeta) + \int_{\Sph} \abs{f^* (\zeta)} ^2 \, d\mu_2 (\zeta).
    \end{equation*}
    We remark that we use here the fact that $\sum_{\abs{\beta}=n} \frac{n!}{\beta!} \abs{\zeta^{\beta}}^2 = \norm{\zeta}^{2n}$ for any $n \in \Z_{\ge 0}$ and $\zeta \in \overline{\B}$. 

    Iterating the above equation, we get
    \begin{equation}
        \varphi_f (n) = \norm{f}_{\mathscr D(\mu)}^2 + \int_{\B} \frac{1-\norm{\zeta}^{2n}}{1-\norm{\zeta}^2} \abs{f(\zeta)}^2 \, d\mu_1 (\zeta) + n \int_{\Sph} \abs{f^* (\zeta)}^2 \, d\mu_2 (\zeta).
    \end{equation}

    For a sequence $a$, write $(\nabla a)(n)=a(n)-a(n+1)$. Applying this difference operator to $\varphi_f$, we obtain
    \begin{equation*}
        \nabla \varphi_f (n) = -\int_{\B} \norm{\zeta}^{2n} \abs{f(\zeta)}^2 \, d\mu_1(\zeta) - \int_{\Sph} \abs{f^{*}(\zeta)}^2 \, d\mu_2 (\zeta) \le 0, \qquad n\ge 0.
    \end{equation*}
    It follows by induction that for $q \ge 2$, 
    \begin{equation}
        \nabla ^{q} \varphi_f (n) = - \int_{\B} (1-\norm{\zeta}^2)^{q-1} \norm{\zeta}^{2n} \abs{f(\zeta)}^2 \, d\mu_1 (\zeta) \le 0, \qquad n \ge 0.
        \label{eq:explicit-varphi-f}
    \end{equation}

    Thus, in particular, $\nabla ^{q} \varphi_f (0) \le 0$ for each $q \ge 1$. Now, 
    \begin{align*}
        \ip{B_{q} (Q_{M_z})f, f } &= \sum_{s=0}^{q} (-1)^{s} \binom{q}{s} \ip{Q_{M_z}^{s} (I) f,f} \\
        & \quad = \sum_{s=0}^{q} (-1)^{s} \binom{q}{s} \varphi_f (s) = \nabla ^{q} \varphi_f (0) \le 0.
    \end{align*}
    This shows that $M_z = (M_{z_1}, \ldots, M_{z_d})$ is jointly completely hyperexpansive.

    Next, we show that $M_z$ is a joint $2$-isometry if and only if $\mu_1=0$. By definition, this is equivalent on the operator side to $B_2(Q_{M_z})=0$. By the above computation, this is true iff $\nabla ^2 \varphi_{f} (0) = 0$ for each $f \in \mathscr D(\mu)$, that is from Equation \ref{eq:explicit-varphi-f},
    \begin{equation}
        \int_{\B} (1-\norm{\zeta}^2)  \abs{f(\zeta)}^2 \, d\mu_1 (\zeta) = 0, \qquad f\in \mathscr D(\mu).
        \label{eq:two-isom-cond}
    \end{equation}

    Now, if $M_{z}$ is a $2$-isometry, we take $f\equiv 1$ which forces $\mu_1 = 0$ because $1-\norm{\zeta}^2 > 0$ on $\B$. Conversely, if $\mu_1 =0$ then Equation \eqref{eq:two-isom-cond} automatically holds. This completes the proof.
\end{proof}
Next we show the uniqueness of the measure $\mu$ for the joint unitary equivalence of the commuting tuple $M_z.$
\begin{proposition}
    Let $\mu,\lambda\in M_+(\overline{\B}).$ If the commuting tuple $M_z$ on $\mathscr D(\mu)$ is jointly unitarily equivalent to $M_z$ on $\mathscr D(\lambda),$ then $\mu=\lambda.$
\end{proposition}
\begin{proof}
    Let $V$ be an unitary from $\mathscr D(\mu)$ onto $\mathscr D(\lambda)$ such that $V$ intertwines the corresponding multiplication tuple $M_z$ on $\mathscr D(\mu)$ and $\mathscr D(\lambda).$ Note that the joint kernel $$\bigcap_{j=1}^d \ker M_{z_j}^*= \mbox{Span} \{1\},$$ holds true in both the space $\mathscr D(\mu)$ and $\mathscr D(\lambda).$ Indeed, $1$ is orthogonal to each coordinate range because its gradient vanishes and each $z_jf$ vanishes at the origin. Conversely, every nonconstant monomial belongs to a coordinate range, and the polynomials are dense by Proposition \ref{prop:polynomial-density}. Thus the joint adjoint kernel is precisely the space of constants. The intertwining unitary $V$ carries this joint adjoint kernel onto the corresponding one in $\mathscr D(\lambda)$. Therefore $V(1)= e^{i\theta}$ for some $\theta\in [0,2\pi).$ Consider the unitary $U=e^{-i\theta}V.$ Then we have $UM_{z_j}=M_{z_j}U$ for each $j=1,\ldots,d,$ and $U(1)=1.$ Consequently it follows that $U(p)=p$ for any polynomial $p\in \mathbb C[z_1,\ldots,z_d].$ Note that this gives 
    \begin{align*}
        \sum\limits_{j=1}^d \norm{z_jp}^2_{\mathscr D(\mu)} - \norm{p}^2_{\mathscr D(\mu)} =  \sum\limits_{j=1}^d \norm{z_jp}^2_{\mathscr D(\lambda)} - \norm{p}^2_{\mathscr D(\lambda)}, \qquad p\in \mathbb C[z_1,\ldots,z_d].
    \end{align*}
    In view of equation \eqref{eq:diff-identity}, it follows that \begin{align*}
        \int_{\overline{\B}} |p|^2d\mu= \int_{\overline{\B}} |p|^2d\lambda, \qquad p\in \mathbb C[z_1,\ldots,z_d].
    \end{align*}
    By an application of polarization identity we then have \begin{align*}
        \int_{\overline{\B}} p(z) \overline{q(z)}d\mu(z)= \int_{\overline{\B}}  p(z) \overline{q(z)}d\lambda(z), \qquad p,q\in \mathbb C[z_1,\ldots,z_d].
    \end{align*}
    By uniqueness of the moments of the finite measures on $\overline{\B}$, it follows that $\mu=\lambda.$ This completes the proof.
\end{proof}

For $d=1$, it was shown in \cite[Ch IV, Theorem 2.5]{1993multiplication}, that every cyclic, analytic, completely hyperexpansive operator on Hilbert space is unitarily equivalent to $M_z$ on $\mathscr D(\mu)$ for some unique $\mu\in M_+(\overline{\B}).$ We conclude this section by showing that unlike the case of $d=1,$ the operator $M_z$ on $\mathscr D(\mu)$ doesn't serve as model of every analytic, jointly cyclic, jointly completely hyperexpansive operator.

\begin{example}\label{failure of model}
    Consider the construction of Gleason and Richter in \cite[Page 190]{zbMATH05071135} with $c_1>0$ and $c_2=0$. Set $d=2$ and $e_1=(1,0)$. For $p\in\C[z_1,z_2]$, put
    \begin{equation*}
        q_p(\lambda)=\frac{p(\lambda,0)-p(e_1)}{\lambda-1},\qquad \lambda\in\mathbb D.
    \end{equation*}
    Let $\calK$ be the completion of the polynomials in the norm
    \begin{equation*}
        \norm{p}_{\calK}^2=\norm{p}_{H^2(\B)}^2+c_1\norm{q_p}_{H^2(\mathbb D)}^2.
    \end{equation*}
    The natural map from $\calK$ into $H^2(\B)$ is injective. Indeed, suppose $p_n\to0$ in $H^2(\B)$ and $q_{p_n}\to q$ in $H^2(\mathbb D)$. Since $p_n(e_1)=p_n(0,0)+q_{p_n}(0)$, we have $p_n(e_1)\to q(0)$. Passing to pointwise limits in the defining identity for $q_{p_n}$ gives $(1-\lambda)q(\lambda)=q(0)$. Since $(1-\lambda)^{-1}$ has all Taylor coefficients equal to $1$, membership in $H^2(\mathbb D)$ forces $q=0$.

    Now $q_{z_1p}(\lambda)=\lambda q_p(\lambda)+p(e_1)$ and $q_{z_2p}=0$. By orthogonality in $H^2(\mathbb D)$ and the spherical isometry identity on $H^2(\B)$, we have
    \begin{equation*}
        \sum_{j=1}^2\norm{z_jp}_{\calK}^2-\norm{p}_{\calK}^2=c_1\abs{p(e_1)}^2.
    \end{equation*}
    The identity $p(e_1)=p(0,0)+q_p(0)$ shows that evaluation at $e_1$ is bounded. Hence both coordinate multipliers extend boundedly to $\calK$ and act by pointwise multiplication under the above embedding. The constant $1$ is jointly cyclic by construction, and analyticity follows by vanishing to infinite order at the origin. Applying the displayed identity to $z_1p$ and $z_2p$ and summing gives the same defect $c_1\abs{p(e_1)}^2$, since $\sum_{j=1}^2\abs{(e_1)_j}^2=1$. Thus $B_2(Q_{M_z})=0$ on $\calK$ by density and polarization.

    Suppose this tuple were jointly unitarily equivalent to $M_z$ on $\mathscr D(\mu)$ for some $\mu\in M_+(\overline{\B})$. By Theorem \ref{m exp}, $\mu$ is supported on $\Sph$. In $\calK$, the constant $1$ has norm one and is orthogonal to both coordinate ranges since $q_1=0$. By polynomial density, the joint adjoint kernel is therefore the constants, just as in $\mathscr D(\mu)$. As in the preceding proposition, the intertwining unitary can be multiplied by a unimodular constant so that it fixes every polynomial. Comparing the displayed defect identity with \eqref{eq:diff-identity} gives $\int_{\Sph}\abs{p}^2\dd\mu=c_1\abs{p(e_1)}^2$ for every polynomial $p$. Polarization and uniqueness of moments give $\mu=c_1\delta_{e_1}$.

    Finally, $q_{z_2^2}=0$, so $\norm{z_2^2}_{\calK}^2=\norm{z_2^2}_{H^2(\B)}^2$. In $\mathscr D(c_1\delta_{e_1})$ the same polynomial has the additional squared norm contribution
    \begin{equation*}
        c_1D_{e_1}(z_2^2)=2c_1\int_{\B}\abs{z_2}^2P(z,e_1)\dd V(z)>0.
    \end{equation*}
    This contradicts equality of the polynomial norms.

    For every $d>2$, use the same norm with $H^2(\B)$ and the slice $p(\lambda,0,\ldots,0)$, taking $e_1=(1,0,\ldots,0)$. The injectivity argument is identical, and $q_{z_jp}=0$ for $2\le j\le d$. The spherical isometry identity on $H^2(\B)$ gives the same defect $c_1\abs{p(e_1)}^2$ after summing over all $d$ coordinates. Thus the tuple is jointly cyclic, analytic and jointly $2$-isometric, and any Dirichlet-space model would again require $\mu=c_1\delta_{e_1}$. The additional squared norm contribution for $z_2^2$ is now $(4c_1/d)\int_{\B}\abs{z_2}^2P(z,e_1)\dd V(z)>0$, giving the same contradiction.
\end{example}

\section{Cyclicity}

At a boundary point $\zeta\in\Sph$, we write $f(\zeta)=f^*(\zeta)$ whenever the radial limit exists, using the representative specified in Section 4. In this section, we show that if $f,g\in\mathscr D(\mu)$ satisfy $\abs{g}\le\abs{f}$ on $\B$, then $[g]\subseteq[f]$. Consequently, if $g$ is cyclic, so is $f$.

\begin{proposition}
    For each $\zeta \in \overline{\B}$ and for each $f \in \operatorname{Hol} (\B)$ satisfying $D_{\zeta} (f) < \infty$, we have
    \begin{equation*}
        \abs{f(\zeta)}^2 \lesssim_{d} \norm{f}_{H^2(\B)} ^2 + D_{\zeta} (f).
    \end{equation*}
    \label{prop:rkhs}
\end{proposition}
\begin{proof}
    By Proposition \ref{prop:D-zeta-finite-implies-membership-in-H2}, $f\in H^2(\B)$. At a boundary point, Proposition \ref{Prop:Radial limit exist} gives the radial limit. For both interior and boundary points the pointwise estimate in the proof of Theorem \ref{boundedness of z_j} gives $\abs{f(\zeta)}^2\le 2\norm{f}_{H^2(\B)}^2+2\cdot4^d D_\zeta(f)$.
\end{proof}

Let $\calM(\mathscr D(\mu))$ denote the algebra of holomorphic functions whose multiplication operators are bounded on $\mathscr D(\mu)$. The following result extends \cite[Theorem 8.1.4]{zbMATH06282827}.

\begin{proposition}
    Let $\varphi\in \operatorname{Hol} (\B)$ and assume that $\frac{\partial\varphi}{\partial z_j} \in H^{\infty}(\B)$ for each $j=1,2,\ldots, d$. Then $\varphi \in \calM (\mathscr D(\mu))$. Writing $M_\varphi=\max_{1\le j\le d}\norm{\partial\varphi/\partial z_j}_{H^\infty(\B)}$, we have for each $f\in\mathscr D(\mu)$
    \begin{equation}
        \norm{\varphi f}_{\mathscr D(\mu)}^2\lesssim_{d,\mu}
        \big(\norm{\varphi}_{H^\infty(\B)}^2+M_\varphi^2\big)\norm{f}_{\mathscr D(\mu)}^2.
        \label{eq:multiplier-norm}
    \end{equation}
\end{proposition}
\begin{proof}
    Let $\varphi \in \operatorname{Hol} (\B)$ satisfying $\frac{\partial\varphi}{\partial z_j} \in H^{\infty} (\B)$. An application of Fundamental Theorem of Calculus shows that for $z,w \in \B$, we have
    \begin{equation*}
        \varphi (z) - \varphi (w) = \int_{0}^{1} \sum_{j=1}^{d} \frac{\partial \varphi}{\partial z_j} (w + t(z-w)) (z_j - w_j) \, dt. 
    \end{equation*}
    It follows that 
    \begin{equation}
        \abs{\varphi (z) - \varphi (w)} \lesssim_{d} \max_{1\le j \le d} \norm{\frac{\partial \varphi}{\partial z_j}}_{H^\infty} \norm{z-w}, \qquad z,w \in \B.
        \label{eqn:Lipschitz}
    \end{equation}
    This shows that $\varphi$ is Lipschitz continuous and extends continuously upto $\overline{\B}$.
    
    Let $f\in\mathscr D(\mu)$ and fix $\zeta$ with $D_\zeta(f)<\infty$. Since $\varphi$ is bounded, $\varphi f\in H^2(\B)$. Split the boundary difference as
    \begin{equation*}
        (\varphi f)^*(\eta)-(\varphi f)(\zeta)
        =\varphi(\eta)(f^*(\eta)-f(\zeta))+f(\zeta)(\varphi(\eta)-\varphi(\zeta)).
    \end{equation*}
    Applying \eqref{eq:LDF for Ball} for interior points and Theorem \ref{thm:LocalDouglas} for boundary points yields
    \begin{equation*}
        D_\zeta(\varphi f)\le 2\norm{\varphi}_{H^\infty(\B)}^2D_\zeta(f)+2\abs{f(\zeta)}^2D_\zeta(\varphi).
    \end{equation*}
    The mass identity $\int_{\B}U_{\delta_\zeta}\dd V=1$ from Section 4 and $\norm{\nabla\varphi}^2\le d M_\varphi^2$ give $D_\zeta(\varphi)\le M_\varphi^2$. Integrating the local estimate against $\mu$, applying Theorem \ref{boundedness of z_j}$(2)$ to the term $\int_{\overline{\B}}\abs{f(\zeta)}^2\dd\mu(\zeta)$, and adding the Hardy norm estimate gives \eqref{eq:multiplier-norm}.
\end{proof}

\begin{theorem}
    Let $f \in \mathscr D(\mu)$ and $\varphi \in H^{\infty}$ satisfy $\varphi f \in \mathscr D(\mu)$. Then $\varphi f \in \left[ f \right]$.
\end{theorem}
\begin{proof}
    Let $f \in \mathscr D(\mu)$ and $\varphi \in H^{\infty}$ satisfy $\varphi f \in \mathscr D(\mu)$. Define for each $0 < r < 1$, $\varphi_r (z) := \varphi (rz)$ for each $z \in \B$. We first show that $\varphi_r f \in [f]$ for each $f \in \mathscr D(\mu)$ and each $0< r< 1$.

    For fixed $r\in(0,1)$, $\varphi_r$ is holomorphic in a neighbourhood of $\overline{\B}$. Its Taylor polynomials $s_N(\varphi_r)$ and their first derivatives converge uniformly on $\overline{\B}$ to $\varphi_r$ and its first derivatives. Applying \eqref{eq:multiplier-norm} to $s_N(\varphi_r)-\varphi_r$ gives $s_N(\varphi_r)f\to\varphi_r f$ in $\mathscr D(\mu)$. Thus $\varphi_r f\in[f]$.

    Fix $\zeta\in\overline{\B}$ such that both $D_\zeta(f)$ and $D_\zeta(\varphi f)$ are finite. This holds for $\mu$-almost every $\zeta$. At a boundary point both $f$ and $\varphi f$ then have radial limits. If $f(\zeta)\ne0$, division gives the radial value $\varphi(\zeta)=(\varphi f)(\zeta)/f(\zeta)$ there. For $\sigma$-almost every $\eta\in\Sph$ we have
    \begin{align*}
        f(\zeta)(\varphi^*(\eta)-\varphi(\zeta))
        &=(\varphi f)^*(\eta)-(\varphi f)(\zeta)\\
        &\quad-\varphi^*(\eta)(f^*(\eta)-f(\zeta)).
    \end{align*}
    The interior and boundary local formulas therefore give
    \begin{equation}\label{eq:mult-estimate}
        \abs{f(\zeta)}^2D_\zeta(\varphi)\le 2D_\zeta(\varphi f)+2\norm{\varphi}_{H^\infty(\B)}^2D_\zeta(f).
    \end{equation}
    Applying the local product estimate in the preceding proof to $\varphi_r$, followed by Proposition \ref{prop:dilate-estimate} and \eqref{eq:mult-estimate}, gives
    \begin{equation*}
        D_\zeta(\varphi_r f)\lesssim_d D_\zeta(\varphi f)+\norm{\varphi}_{H^\infty(\B)}^2D_\zeta(f).
    \end{equation*}
    If $f(\zeta)=0$, then $(\varphi_r f)(\zeta)=0$. The same local formulas directly give
    \begin{equation*}
        D_\zeta(\varphi_r f)=\int_{\Sph}\frac{\abs{\varphi_r(\eta)f^*(\eta)}^2}{\norm{\eta-\zeta}^{2d}}\dd\sigma(\eta)
        \le\norm{\varphi}_{H^\infty(\B)}^2D_\zeta(f).
    \end{equation*}
    Integrating against $\mu$ and adding the Hardy norm estimate yields, uniformly for $0<r<1$,
    \begin{equation*}
        \norm{\varphi_r f}_{\mathscr D(\mu)}^2\lesssim_d
        \norm{\varphi f}_{\mathscr D(\mu)}^2+\norm{\varphi}_{H^\infty(\B)}^2\norm{f}_{\mathscr D(\mu)}^2.
    \end{equation*}
    Choose $r_j\uparrow1$. By weak sequential compactness of bounded sequences in a Hilbert space, a subsequence of $\varphi_{r_j}f$ converges weakly to some $u\in\mathscr D(\mu)$. Continuity of point evaluations gives $u(z)=\varphi(z)f(z)$ for every $z\in\B$. Since $[f]$ is a closed linear subspace, it is weakly closed, and consequently $\varphi f\in[f]$.
\end{proof}

\begin{corollary}
    Let $f,g \in \mathscr D(\mu)$ satisfying 
    \begin{equation*}
        \abs{g(z)} \le \abs{f(z)}, \qquad z \in \B,
    \end{equation*}
    then $g \in [f]$. Hence, $[g] \subset [f]$ and if $g$ is cyclic then so is $f$.
\end{corollary}
\begin{proof}
    If $f\equiv0$, then $g\equiv0$. Otherwise $g/f$ is holomorphic and bounded by $1$ off the zero set of $f$. By the removable singularity theorem for locally bounded holomorphic functions across analytic sets, it extends to $\varphi\in H^\infty(\B)$ with $\norm{\varphi}_{H^\infty(\B)}\le1$. Then $g=\varphi f\in[f]$ by the preceding theorem. Joint invariance gives $[g]\subseteq[f]$, hence the cyclicity assertion.
\end{proof}

\bibliographystyle{amsplain}

\bibliography{main}

\end{document}